\documentclass[11pt,a4paper]{article}

\usepackage[T1]{fontenc}
\usepackage{lmodern}
\usepackage{amsmath,amssymb,amsthm,mathtools}
\usepackage{geometry}
\usepackage{booktabs}
\usepackage{microtype}
\usepackage{xcolor}
\usepackage[numbers,sort&compress]{natbib}
\usepackage[colorlinks=true,linkcolor=blue!45!black,
  citecolor=green!35!black,urlcolor=blue!50!black]{hyperref}

\newtheorem{theorem}{Theorem}[section]
\newtheorem{proposition}[theorem]{Proposition}
\newtheorem{lemma}[theorem]{Lemma}
\newtheorem{corollary}[theorem]{Corollary}
\theoremstyle{remark}

\newcommand{\Z}{\mathbb Z}

\allowdisplaybreaks[2]
\newcommand{\e}{\varepsilon}
\newcommand{\T}{\mathbb T}
\newcommand{\R}{\mathbb R}
\newcommand{\SSS}{\mathfrak S}
\newcommand{\dd}{\,\mathrm d}
\newcommand{\llp}{\ll_{\e}}
\newcommand{\ph}{\varphi}
\newcommand{\id}{\mathbf 1}
\newcommand{\cL}{\mathcal L}
\newcommand{\cN}{R_1}
\newcommand{\cD}{\mathcal D}
\newcommand{\sstar}{\sideset{}{^*}\sum}
\newcommand{\Narc}{\mathfrak N}
\newcommand{\narc}{\mathfrak n}
\newcommand{\Rc}{R_2}
\newcommand{\rotE}{\mathbb E}
\newcommand{\dyadic}{\text{dyadic}}
\newcommand{\rotR}{\mathcal R}
\newcommand{\rotA}{\mathcal A}
\newcommand{\rotU}{\mathcal U}
\newcommand{\rotX}{\mathcal X}
\newcommand{\rotB}{\mathcal B}
\newcommand{\rotM}{\mathfrak M}
\newcommand{\rotm}{\mathfrak m}
\newcommand{\rotF}{\mathbb F}
\hypersetup{pdftitle={Sums of eight cubes of primes},
  pdfauthor={Yuchen Ding, Huixi Li, Zhixin Liu, Yu-Chen Sun and Lilu Zhao}}

\newcommand{\affiliationlayout}{\raggedright\hangindent=1.8em\relax}
\title{Sums of eight cubes of primes}
\author{%
Yuchen Ding\thanks{\affiliationlayout School of Mathematical Sciences, Yangzhou University,
Yangzhou, China, and HUN-REN Alfr\'ed R\'enyi Institute of Mathematics,
Budapest, Hungary. Email~\mbox{\href{mailto:ycding@yzu.edu.cn}{ycding@yzu.edu.cn}}.}%
\and
Huixi Li\thanks{\affiliationlayout School of Mathematical Sciences and LPMC,
Nankai University, Tianjin, China. Email~\mbox{\href{mailto:lihuixi@nankai.edu.cn}{lihuixi@nankai.edu.cn}}.}%
\and
Zhixin Liu\thanks{\affiliationlayout School of Mathematics,
Tianjin University, Tianjin, China. Email~\mbox{\href{mailto:zhixinliu@tju.edu.cn}{zhixinliu@tju.edu.cn}}.}%
\and
Yu-Chen Sun\thanks{\affiliationlayout School of Mathematics, University of Bristol,
Bristol, England. Email~\mbox{\href{mailto:yuchensun93@163.com}{yuchensun93@163.com}}.}%
\and
Lilu Zhao\thanks{\affiliationlayout School of Mathematical Science,
University of Science and Technology of China, Hefei, China. Email~\mbox{\href{mailto:zhaolilu@ustc.edu.cn}{zhaolilu@ustc.edu.cn}}.}%
}
\date{}
\begin{document}

\makeatletter
\begingroup
\let\@fnsymbol\@arabic
\renewcommand{\and}{\quad}
\maketitle
\endgroup
\makeatother

\begin{abstract}
In this paper, we prove that every sufficiently large even integer $n$
is a sum of eight cubes of distinct primes. We give an asymptotic
formula when two primes have order $n^{1/3}$ and the other six lie in
two shorter ranges. When all eight primes have order $n^{1/3}$, we
obtain at least $n^{4/3}\exp\{-C(\log\log n)^4\}$ ordered
representations. This lower bound remains valid if we exclude any
prescribed set of at most $T/(\log T)^{1500}$ primes, where $T=n^{1/3}$.
Both proofs use a mean square estimate for sums of four cubes.
In the first proof we fix the difference of two primes and estimate
a fourth moment by the Kuznetsov formula. In the second we fix the
sums of two pairs of primes and average the prime weights over
lattices on which a binary quadratic form takes the same values.
\end{abstract}


\section{Introduction}

Hua~\cite[Chapter VIII, \S5, Corollary~3]{Hua} proved that every
sufficiently large odd integer is a sum of nine cubes of primes.
For eight cubes the corresponding question is whether the equation
\begin{equation}\label{eq:eight}
 n=p_1^3+p_2^3+\cdots+p_8^3
\end{equation}
is soluble in primes for every sufficiently large even integer $n$.
In 2010 Liu and L\"u~\cite[p.~171, (1.3)]{LL} conjectured that
the necessary congruence conditions suffice. Kawada~\cite[Conjecture~1]{Kaw20}
stated the conjecture in the above form in 2020.

One approach is to estimate the number $E_8(X)$ of even positive integers
$n\le X$ for which \eqref{eq:eight} has no solution. In 2002
Wooley~\cite{Woo} obtained $E_8(X)\ll_\e X^{11/36+\e}$.
In 2010 Kawada and Wooley~\cite[Theorem~1.5]{KW} proved that
$E_8(X)\ll X^{3/14}$. For the subsequent bound
$E_8(X)\ll_\e X^{1/6+\e}$ of Zhao~\cite{Zhao} in 2014, see also
Chen~\cite[\S1]{Chen}, who considered the problem in short intervals.

Another approach is to fix $n$ and relax the condition on $p_8$.
In 1951 Roth~\cite{Roth} proved that every sufficiently large integer
is a sum of seven cubes of primes and one cube of a positive integer.
For even $n$, Br\"udern~\cite[p.~462]{Br} showed in 1995 that this
integer can be taken to have at most four prime factors, counted
with multiplicity. In 1997 Kawada~\cite{Kaw} reduced four to three.
In 2019 Kawada and Zhao~\cite{KZ} proved that one can take $p_8$
to be the product of two primes.

The difficulty in passing from nine cubes to eight can be seen
from Hua's lemma~\cite[Lemma~2.5]{Vaughan}. For $T=n^{1/3}$ we have
\begin{equation*}
 \int_0^1\left|\sum_{1\le x\le T}e(\alpha x^3)\right|^8\dd\alpha
 \ll_\e T^{5+\e},
 \qquad e(t)=\exp(2\pi it).
\end{equation*}
With nine sums, one can still use a pointwise bound for the remaining
sum on the minor arcs. With eight sums, the expected main term with
logarithmic weights already has order $T^5$.

In this paper we prove the conjecture with the further condition that
the eight primes are distinct. We treat two different ranges of the primes.

\subsection{Primes in diminishing ranges}
Write $x\sim X$ for $X<x\le 2X$ when specifying a range.
Fix $0<s\le10^{-4}$ and put
\begin{equation}\label{sizes}
 P=\tfrac12 n^{1/3},\qquad Q=P^{3/4+s},\qquad R=Q^{5/6}.
\end{equation}
Let $\cN(n)$ denote the number of ordered solutions of \eqref{eq:eight}
in distinct primes satisfying
\begin{equation}\label{rep}
 p_1,p_2\sim P,\qquad p_3,p_4\sim Q,\qquad p_5,\ldots,p_8\sim R.
\end{equation}
Write $e_q(t)=e(t/q)$ and put
\begin{equation*}
 C(q,a)=\frac1{\ph(q)}\sstar_{r\bmod q}e_q(ar^3),\qquad
 \SSS(n)=\sum_{q\ge1}\sstar_{a\bmod q} C(q,a)^8 e_q(-an),
\end{equation*}
where the star restricts the sum to reduced residue classes.
Our first result is the following.

\begin{theorem}\label{main}
As $n$ tends to infinity through even integers, we have
\begin{equation}\label{asymp}
 \cN(n)\sim c_8\SSS(n)\frac{Q^2R^4}{P(\log P)^2(\log Q)^2(\log R)^4},
 \qquad c_8=\frac19\int_1^7\frac{\dd t}{(t(8-t))^{2/3}} .
\end{equation}
The singular series is bounded above and bounded away from zero
uniformly for even $n$.
\end{theorem}

In particular, for every sufficiently large even $n$ we have
\begin{equation*}
 \cN(n)\asymp_s \frac{n^{1+16s/9}}{(\log n)^8}.
\end{equation*}
Since $Q^3=o(n)$, the six smaller cubes together contribute $o(n)$.
This accounts for the occurrence of only two variables in the
singular integral defining $c_8$.

\subsection{Primes of comparable size}
We next require all eight primes to have order $T$. For a set
$\mathcal S$ of primes, let $\Rc(n;\mathcal S)$ count ordered solutions
of \eqref{eq:eight} in distinct primes outside $\mathcal S$ with
\begin{equation}\label{comparable}
 0.009T\le p_i\le0.041T\quad(1\le i\le4),\qquad
 0.4T\le p_i<0.8T\quad(5\le i\le8).
\end{equation}
The first four cubes then contribute less than $n/1000$, leaving
room for each of the other four cubes to be close to $n/4$.

\begin{theorem}\label{thm:rot}
There is an absolute constant $C>0$ such that, for every sufficiently
large even integer $n$ and every set $\mathcal S$ of at most
$T/(\log T)^{1500}$ primes, we have
\begin{equation}\label{clower}
 \Rc(n;\mathcal S)\ge n^{4/3}\exp\{-C(\log\log n)^4\}.
\end{equation}
\end{theorem}

For $\mathcal S=\varnothing$, the expected order is $T^5/(\log T)^8$.
Thus \eqref{clower} gives a lower bound within a factor $T^{1+o(1)}$
of the expected order. The uniformity in $\mathcal S$ gives the
following consequence.

\begin{corollary}
Every sufficiently large even integer $n$ has $\gg T/(\log T)^{1500}$
representations satisfying \eqref{comparable} in which no prime occurs
more than once among all the representations.
\end{corollary}
\begin{proof}
After each choice put its eight primes into $\mathcal S$ and apply
Theorem~\ref{thm:rot} again as long as $|\mathcal S|\le T/(\log T)^{1500}$.
\end{proof}

\subsection{The two proofs}
The following identities explain the different uses of a pair of cubes.
\begin{equation}\label{pairing}
 \begin{aligned}
 (a+x)^3-(a-x)^3&=2x^3+6xa^2,\\
 (a+x)^3+(a-x)^3&=2a^3+6ax^2.
 \end{aligned}
\end{equation}
In the proof of Theorem~\ref{main} we take the absolute square of the
sum over $p\sim P$. The other six cubes restrict the difference of
the two primes to $O(Q^3/P^2)$ after a suitable majorization.
For each fixed difference the first identity in \eqref{pairing}
leaves a quadratic sum. We sum over a dyadic interval of differences
and estimate the fourth moment of the resulting sum away from
rationals of small denominator. Here we apply the Kuznetsov formula
with one Kloosterman index fixed. Near these rationals we keep the
cubic sum over the second range.

For Theorem~\ref{thm:rot} we write the first four primes as
$a\pm x,b\pm y$. By the second identity in \eqref{pairing}, once
$a,b$ are fixed it suffices to preserve $ax^2+by^2$. We choose the
centres so that this form has many equivalent restrictions to
sublattices of index $H$. Averaging over these lattices allows us
to replace four prime weights by sieve weights. In the mean square
of the error we single out one of the eight prime weights. The other
seven forms and the form restricting the centres to an interval fall
into four groups. Four applications of Cauchy's inequality then give
the $U^4$ norm of the error in one weight.

The two proofs can be read independently after Section~\ref{common}.
Lemma~\ref{rot:progression} there treats four cubes of two different
sizes and also saves a full modulus when their sum is restricted to
a progression. For Theorem~\ref{main}, Section~\ref{dim:setup}
reduces the problem to two arc estimates and proves the first.
Section~\ref{local} gives the second subject to two lemmas proved
in Sections~\ref{diff}--\ref{spec}. For Theorem~\ref{thm:rot},
Sections~\ref{rot:setup} and~\ref{rot:replace} give the lattice
construction and the approximation to the prime weights.
Sections~\ref{rot:arcs} and~\ref{major} evaluate the resulting
integral and deal with the excluded primes.

We use natural logarithms. The letter $\e$ denotes an arbitrarily small
positive number which may vary at each occurrence. Implied constants
may depend on $\e$, on $s$ in Theorem~\ref{main} and on the fixed
smooth functions. The thresholds for $n$ are ineffective owing to
Siegel's theorem. We collect the main notation below.

\begin{center}
\begin{tabular}{@{}l p{0.70\linewidth}@{}}
\toprule
Symbol & Meaning \\
\midrule
$T$, $P,Q,R$ & $n^{1/3}$ and the three lengths in \eqref{sizes} \\
$\T$, $\|\alpha\|$ & $\R/\Z$ with mass one, and the distance from $\alpha$ to $\Z$ \\
$\widehat f(\xi)$ & $\int f(t)e(-\xi t)\dd t$ on $\T$ or $\R$ as appropriate \\
$\rotE$, $\id_E$ & Normalized average and the indicator of $E$ \\
$\tau_j$, $\tau$, $\omega$ & Ordered $j$-fold divisor function, $\tau_2$ and the number of distinct prime divisors \\
$C(q,a)$, $\SSS(n)$ & Normalized cubic sum and singular series \\
$H_0$, $H$ & Scale of the differences in Section~\ref{local} and lattice index in Section~\ref{rot:setup}, respectively \\
$\Narc,\narc$ & Major and minor arcs for Theorem~\ref{main} \\
$\rotM,\rotm$ & Major and minor arcs in the variable $\theta$ for Theorem~\ref{thm:rot} \\
\bottomrule
\end{tabular}
\end{center}

\section{Two lemmas on sums of cubes}\label{common}

\subsection{Complete sums and the singular series}
The same normalized cubic sum $C(q,a)$ occurs in both proofs.
For the second proof we shall also need a congruence in four variables.

\begin{lemma}\label{units}
For $(q,a)=1$ we have $|C(q,a)|\llp q^{-1/2+\e}$. For $j\ge2$ and $p\nmid a$ we have
$C(p^j,a)=0$ unless $p^j=9$. If $p\ge5$ is prime and $p\ne7$,
every residue modulo $p$ is a sum of four unit cubes.
The singular series converges absolutely and satisfies
\begin{equation}\label{ss}
 1\ll\SSS(n)\ll1\qquad (2\mid n).
\end{equation}
\end{lemma}
\begin{proof}
For $p\ne3$ and $j\ge2$ sum over the lifts $t+p^{j-1}b$ of a unit
modulo $p^{j-1}$. The extra phase is $e(3at^2b/p)$ and sums to zero.
For $p=3$, $j\ge3$ take $t+3^{j-2}b$ with $b\bmod9$ and use
$e(at^2b/3)$. At a prime $p\equiv2\bmod3$ cubing permutes the units
and $\ph(p)C(p,a)=-1$. At $p\equiv1\bmod3$ count cube roots with the two
nonprincipal cubic characters. Each character Gauss sum has modulus
$\sqrt p$, whence $|\ph(p)C(p,a)|\le1+2\sqrt p$. The Chinese remainder
theorem gives the bound and
\begin{equation}\label{localtail}
 \sstar_{a\bmod q}|C(q,a)|^8\llp q^{-3+\e},
 \qquad
 \sum_{q>Z}\sstar_{a\bmod q}|C(q,a)|^8\ll Z^{-1}\quad (Z\ge1).
\end{equation}
For $p\ge5$, $p\ne7$, the unit cubes cover all units if
$p\equiv2\bmod3$. If $p\equiv1\bmod3$, there are $(p-1)/3$
unit cubes and $4(p-1)/3-3\ge p$ for $p\ge13$. In both cases
the Cauchy--Davenport theorem~\cite{Davenport} gives the assertion about four cubes.

Put $l_p=p$ for $p\ne3$ and $l_3=9$. The factor at $p$ in the
Euler product for $\SSS(n)$ is $l_p$ times the probability that
eight independent uniform units modulo $l_p$ have cubes summing
to $n$ modulo $l_p$. This follows by expanding the congruence and
reducing each additive character to its conductor. At $2$ the
condition is that $n$ be even. At $7$ and $9$ the unit cubes
are $\pm1$, and eight of them cover every residue. For the other
primes we use the preceding assertion about four cubes. Each fixed
factor is thus bounded below for even $n$ by a positive constant
depending only on $p$. The factors at large primes are
$1+O(p^{-3})$ uniformly in $n$, proving \eqref{ss}.
\end{proof}

\subsection{Four cubes in an arithmetic progression}
In the first proof we take $h=1$ and $W=R^{6/5}$. In the second
we take $h=H^2$ and the two lengths equal. The following estimate
saves a factor $h$ in the latter case. We use the congruence before
differencing, so that the difference of one pair is a multiple of $h$.

\begin{lemma}\label{rot:progression}
Let $2\le R\le W\le R^{6/5}$ and $1\le h\le R^{1/20}$, with
$p\equiv2\bmod3$ for every prime $p\mid h$. For $1\le j\le4$ let
$r_j(m)$ count ordered representations of $m$ as a sum of four
cubes, with the first $j$ bases in $[W,2W]$ and the others in
$[R,2R]$. All bases are integers coprime to $h$. Uniformly in $b$,
\begin{equation}\label{mixprog}
 \sum_{m\equiv b\bmod h}r_j(m)^2
 \ll \frac{W^{2j-3}R^{8-2j}}h(\log(2W))^{100}.
\end{equation}
The same bound holds on restricting any of the four intervals to
an arbitrary subset.
\end{lemma}

\begin{proof}
It suffices to take the full intervals. Write $\mathcal D_U$ for the integers
in $[U,2U]$ coprime to $h$. For $U=W,R$ put
\begin{equation*}
 F_U(\alpha)=\sum_{x\in\mathcal D_U}e(\alpha x^3),\quad
 B_W(\alpha)=\rotE_{a\bmod h}|F_W(\alpha+a/h)|^2,
\end{equation*}
where $\rotE$ denotes the normalized average. Project the product
$F_W^j F_R^{4-j}$ onto the frequencies $b\bmod h$. Separating
one factor $F_W$ by Cauchy's inequality, we obtain
\begin{align*}
 \sum_{m\equiv b\bmod h}r_j(m)^2
 &=\int_{\T}\left|\rotE_{a\bmod h}e(-ab/h)
       (F_W^j F_R^{4-j})(\alpha+a/h)\right|^2\dd\alpha\\
 &\le\int_{\T} B_W |F_W|^{2j-2}|F_R|^{8-2j}\dd\alpha .
\end{align*}
Here we used the period $1/h$ of $B_W$. By H\"older's inequality
the last integral is at most
\begin{equation*}
 K(W,W)^{(j-1)/3} K(W,R)^{(4-j)/3},\qquad
 K(W,R)=\int_{\T} B_W |F_R|^6\dd\alpha.
\end{equation*}
Thus we need only bound $K(W,R)$.

For each $p^a\parallel h$ we have $(3,\ph(p^a))=1$.
Thus cubing permutes the units modulo $h$, so $B_W$ counts pairs of
bases congruent modulo $h$. Write
\begin{equation*}
 D_a(\alpha)=\sum_{x,x+a\in\mathcal D_W}
                  e\big(\alpha((x+a)^3-x^3)\big),\qquad
 J=\left\lfloor\frac{100R^3}{hW^2}\right\rfloor .
\end{equation*}
The frequencies of $|F_R|^6$ have absolute value at most $24R^3$,
whereas $(x+hj)^3-x^3\ge3W^2hj$. Hence in $K(W,R)$ we may replace
$B_W$ exactly by
\begin{equation*}
 B_W^\circ=|\mathcal D_W|+2\Re\sum_{1\le j\le J}D_{hj}.
\end{equation*}
After this truncation Cauchy's inequality gives
\begin{equation*}
 K(W,R)^2\le E(W,R)\int_{\T}|F_R|^8\dd\alpha,\qquad
 E(W,R)=\int_{\T}|B_W^\circ|^2|F_R|^4\dd\alpha .
\end{equation*}

Let $R_4(m)$ count $x_1^3+x_2^3-x_3^3-x_4^3=m$ in $\mathcal D_R^4$.
The frequency in $|D_{hj}|^2$ arising from $x+t,x$ is
$3hjt(2x+hj+t)$. For nonzero frequency $m$ its sign determines
the sign of $t$, and the three positive factors $j,|t|,3(2x+hj+t)$
of $|m|/h$ determine $j,t,x$. The zero frequency contributes
$O(W)$ for each $j$. Applying Cauchy's inequality in $j$ and then
orthogonality gives
\begin{equation}\label{rot:jh}
 E(W,R)\ll (W^2+J^2 W)R_4(0)
       +J\sum_{\substack{0<|m|\le32R^3\\h\mid m}}R_4(m)\tau_3(|m|/h).
\end{equation}

We record a divisor estimate which we shall use again for the
lattices. For $z\ge2$ and each fixed positive integer $j$,
\begin{equation}\label{divisor}
 \sum_{m\le z}\tau(m)^j
 \le z\sum_{m\le z}\frac{\tau(m)^j}{m}
 \le z\prod_{p\le z}\left(1+\frac{2^j}{p}+O_j(p^{-2})\right)
 \ll_j z(\log z)^{2^j}.
\end{equation}
If $x^3+y^3=m$ with positive $x,y$, the divisor $x+y$ of $m$
determines $xy$. Hence there are at most $2\tau(m)$ ordered pairs.
Summing this bound over the first pair in $R_4(0)$ and using
$x^3+y^3=(x+y)(x^2-xy+y^2)$, we find by Cauchy's inequality that
\begin{equation*}
 R_4(0)^2\ll
 \Big(\sum_{x,y\in\mathcal D_R}\tau(x+y)^2\Big)
 \Big(\sum_{x,y\in\mathcal D_R}\tau(x^2-xy+y^2)^2\Big)\ll R^4(\log R)^{12}.
\end{equation*}
Indeed $x+y$ has $O(R)$ representations, and an Eisenstein norm $m$
has at most $6\tau(m)$ by unique factorization.

For the other frequencies we shorten the divisor sum so that
each resulting modulus is smaller than $R$.
For $1\le m\le32R^3$ we have $\tau_3(m)\ll\sum_{d\mid m,\,d\le R^{9/10}}\tau_3(d)^4$.
Set aside the $O(1)$ prime factors exceeding $R^{1/10}$. Group the
others successively, closing each group when its product reaches $R^{4/5}$.
For large $R$ there are at most four groups including an unfinished one.
Each group has product at most $R^{9/10}$. By submultiplicativity
we may take $d$ to be the product with largest $\tau_3(d)$, or $d=1$
if there is no group.

For $h\mid l$ let $C_h(l)$ count the solutions modulo $l$ of
$x_1^3+x_2^3\equiv x_3^3+x_4^3\bmod l$ with each $x_i$ coprime to $h$.
At $p^a\parallel l$ with $p\mid h$, three units determine at most one
fourth unit, giving the bound $p^{3a}$ with constant one. For $p\nmid h$
the unrestricted count $C_1(p^a)$ is at most $26p^{3a}$. Indeed a unit
coordinate gives at most $12p^{3a}$ choices in all, since a unit
has at most three cube roots modulo a prime power. Nonunits in all four positions give
$p^{4(a-1)}$ for $a=1,2$ and $p^8C_1(p^{a-3})$ for $a\ge3$, proving the
claim by induction. At $p\ge5$ orthogonality gives $C_1(p)\le p^3+16p^2$,
since a nontrivial complete cubic sum vanishes for $p\equiv2\bmod3$ and
otherwise is the sum of two cubic character Gauss sums.

It follows that $C_h(hd)\le(hd)^3g_1(d)$, with $g_1$ multiplicative,
$g_1(p)=1+16/p$, $g_1(p^a)=26$ for $a\ge2$ (use $C_1(p)\le p^4$ at $2,3$).
Now $d\mid m/h$ implies $hd\mid m$, and $hd\le R^{19/20}$ for the
divisors under consideration. Each admissible residue class of
quadruples therefore contributes $O((R/(hd))^4)$ points. It follows that
\begin{align*}
 \sum_{\substack{0<|m|\le32R^3\\h\mid m}}R_4(m)\tau_3(|m|/h)
 &\ll\sum_{d\le R^{9/10}}\tau_3(d)^4(R/(hd))^4 C_h(hd)\\
 &\ll \frac{R^4}h\sum_{d\le R^{9/10}}\frac{\tau_3(d)^4g_1(d)}d
 \ll \frac{R^4}h(\log R)^{81}.
\end{align*}
The last inequality follows from the Euler factors $1+81/p+O(p^{-2})$.
We have $W^4h^2\le R^5$ and $R\le W$. Thus \eqref{rot:jh} gives
\begin{equation*}
 E(W,R)\ll
 \big(W^2R^2+J^2WR^2+JR^4/h\big)(\log(2R))^{81}
 \ll\frac{R^7}{h^2W^2}(\log(2R))^{81}.
\end{equation*}
First take $W=R$ and $h=1$. Then $K(R,R)=\int_{\T}|F_R|^8$,
so division gives $K(R,R)\ll R^5(\log(2R))^{81}$. This also bounds
the eighth moment for any $h$, by counting solutions. Substitution
back into the bound for $K(W,R)^2$ now yields
\begin{equation*}
 K(W,R)\ll \frac{R^6}{hW}(\log(2R))^{81}.
\end{equation*}
This proves \eqref{mixprog} by the interpolation above.
\end{proof}

\section{The major arcs and the proof of Theorem~\ref{main}}\label{dim:setup}
In Sections~\ref{dim:setup}--\ref{spec} we use the lengths in
\eqref{sizes} and put $L=\log P$. Thus $n=8P^3$. We follow the
choice of unequal ranges in Kawada and Zhao~\cite{KZ} and
Kawada~\cite[\S\S4, 6]{Kaw20}, with a change in the six smaller
variables. The letters $p,p'$ denote primes. Put
\begin{equation*}
 f_W(\alpha)=\sum_{p\sim W}(\log p)e(p^3\alpha),\qquad
 g(\alpha)=f_R(\alpha),\qquad G(\alpha)=|f_Q(\alpha)^2g(\alpha)^4|.
\end{equation*}
For a measurable set $\mathfrak B\subset\T$ write
\begin{equation*}
 I(\mathfrak B)=\int_{\mathfrak B}|f_P(\alpha)|^2G(\alpha)\dd\alpha,
 \qquad I_0=\int_0^1G(\alpha)\dd\alpha.
\end{equation*}
Integrals without limits are over $\T$. Put
\begin{equation*}
 r(n;\mathfrak B)=\int_{\mathfrak B}
 f_P(\alpha)^2 f_Q(\alpha)^2 g(\alpha)^4 e(-n\alpha)\dd\alpha.
\end{equation*}
By orthogonality $r(n;\T)$ counts the solutions of \eqref{eq:eight}
in the ranges \eqref{rep} with weight $\prod_{j=1}^8\log p_j$,
allowing repetitions.
We choose the major arcs wide enough to obtain a power saving for
$g$ on their complement. Let $\rho=10^{-4}$ and put
\begin{equation*}
 \Narc(q,a)=\{\alpha\in\T:\|\alpha-a/q\|\le P^{1/100}R^{-3}\},
 \quad \Narc=\bigcup_{q\le P^\rho}\ \bigcup_{\substack{1\le a\le q\\(a,q)=1}}
 \Narc(q,a),\quad \narc=\T\setminus\Narc.
\end{equation*}
The centres are separated by at least $P^{-2\rho}$, so the arcs
are disjoint. Put $Y_0=P^{-1}Q^2R^4$. For a fixed $A>0$ let
\begin{equation*}
 \mathfrak C_A=
 \bigcup_{q\le L^A}\ \bigcup_{\substack{1\le a\le q\\(a,q)=1}}
 \{\alpha\in\T:\|\alpha-a/q\|\le L^{4A}/P^3\}.
\end{equation*}
We shall use the following two estimates. The first concentrates
the integral on the much shorter arcs $\mathfrak C_A$.

\begin{proposition}\label{mainarc}
For each fixed $E>0$ and all sufficiently large fixed $A=A(E)$,
\begin{equation}\label{centralmass}
 I(\Narc\setminus\mathfrak C_A)\ll_{s,E,A}Y_0L^{-E},
 \qquad I(\Narc)\ll_s Y_0 .
\end{equation}
Moreover, for even $n$,
\begin{equation*}
 r(n;\Narc)=c_8\SSS(n)Y_0+O_{s,E}(Y_0 L^{-E}).
\end{equation*}
\end{proposition}

\begin{proposition}\label{minarc}
For some $\delta=\delta(s)>0$ we have
\begin{equation*}
 I(\narc)\ll_s Y_0P^{-\delta}.
\end{equation*}
\end{proposition}

Before deducing Theorem~\ref{main}, we record the mean value
needed to remove repetitions. By orthogonality and positivity,
we may replace the prime variables by integers and bound the
logarithmic weights by $O((\log(2U))^6)$. Thus, for
$1\le V\le U^{5/6}$, by
Br\"udern and Wooley~\cite[Lemma 2.3]{BW},
\begin{equation*}
 \int |f_U|^2|f_V|^4\llp U^{1+\e}V^2.
\end{equation*}
Consequently, for $1\le W\le V\le U^{5/6}$, Cauchy's inequality gives
\begin{equation}\label{triple}
 \int |f_U f_V f_W|^2
 \le\left(\int |f_U|^2 |f_V|^4\right)^{1/2}
     \left(\int |f_U|^2 |f_W|^4\right)^{1/2}
 \llp U^{1+\e}VW.
\end{equation}

\begin{proof}[Proof of Theorem~\ref{main}]
Since $|r(n;\narc)|\le I(\narc)$, Propositions~\ref{mainarc}
and~\ref{minarc} give
\begin{equation*}
 r(n;\T)=\big(c_8\SSS(n)+o(1)\big)Y_0.
\end{equation*}
For large $P$ the three intervals in \eqref{rep} are disjoint.
Fix a repeated prime $p\sim W$ and its two positions. The other six
variables contribute at most the integral of the absolute value of
the corresponding product of six sums. Since
$\sum_{p\sim W}(\log p)^2\ll W\log W$, the total contribution $\Delta$
from repetitions satisfies
\begin{align*}
 \Delta&\ll L\left(P\int|f_Q|^2|g|^4+
       Q\int|f_P|^2|g|^4+R\int |f_P f_Qg|^2\right)\\
 &\llp P^{1+\e}QR^2
 =P^{-8s/3+\e}\cdot P^{-1}Q^2R^4,
\end{align*}
by \eqref{triple} with $(U,V,W)=(Q,R,R),(P,R,R)$ and $(P,Q,R)$.
Here $Q\le P^{5/6}$, and we choose $\e<8s/3$. Removing the weights
by $\log p=\log W+O(1)$ for $p\sim W$ now gives \eqref{asymp}.
\end{proof}

\subsection{The major arcs}
Recall $C(q,a)$ from Section~\ref{common} and put
\begin{equation*}
 v(\beta)=\int_P^{2P}e(\beta t^3)\dd t,
 \qquad Z_0=\frac{P^{1/100}}{Q^3},\qquad Z_1=\frac{P^{1/100}}{R^3}.
\end{equation*}
By Lemma~\ref{units} we have \eqref{ss} and
$\sstar_{a\bmod q}|C(q,a)|^8\llp q^{-3+\e}$.
The major arcs have radius $Z_1$, but we shall approximate $f_P$
only on the shorter arcs of radius $Z_0$. Even there $P^3Z_0$ grows
as a power of $P$, so we use a mean square approximation.

\begin{lemma}\label{gall}
Let $A,D>0$ be fixed. For $q\le L^A$ and $(q,a)=1$ we have
\begin{equation}\label{gal}
 \int_{-Z_0}^{Z_0}|f_P(a/q+\beta)-C(q,a)v(\beta)|^2\dd\beta
 \ll_{A,D}P^{-1}L^{-D}.
\end{equation}
\end{lemma}

\begin{proof}
For a character $\chi$ modulo $q$ write $\delta_\chi=1$ or $0$
according as $\chi$ is principal or not. Put
\begin{equation*}
 u(\beta)=\sum_{m\sim P}e(m^3\beta),\qquad
 W(\chi,\beta)=\sum_{p\sim P}(\log p)\chi(p)e(p^3\beta)-\delta_\chi u(\beta).
\end{equation*}
We apply J.~Liu~\cite[Lemma 4.1(ii), (4.8) and (4.11)]{Liu} with
$k=3$, $x_1=x_2=P$ and $N=n$. The two parameters denoted by
$P,Q$ there are $P^{4/5}$ and $nP^{-4/5}$, respectively.
For a prescribed $E>D/2$ take the cutoff $(\log n)^B$ with
$B\ge A$ sufficiently large. For $r\le L^A$ and $0<\e<1/30$ we have
\begin{equation*}
 (\log n)^{2E}\le P^{4/5}\le P^{5/6-\e},\qquad
 rnZ_0\ll P^{19/25-3s}L^A=o(P^{4/5}).
\end{equation*}
We may therefore restrict the sum to $r\le L^A$ and the integrals
to $|\beta|\le Z_0$. For primitive characters this gives
\begin{equation*}
 \sum_{r\le L^A}\sstar_{\chi\bmod r}
 \left(\int_{-Z_0}^{Z_0}|W(\chi,\beta)|^2\dd\beta\right)^{1/2}
 \ll_{A,E} Pn^{-1/2}L^{-E}.
\end{equation*}
Since $p>P>q$,
$W(\chi,\beta)=W(\chi^*,\beta)$ for the character $\chi^*$ inducing
$\chi$. By~\cite[(4.4)]{Liu},
\begin{equation*}
 f_P(a/q+\beta)-C(q,a)u(\beta)
 =\sum_{\chi\bmod q} W(\chi,\beta)
 \frac1{\ph(q)}\sstar_{b\bmod q}\overline{\chi(b)}e_q(ab^3).
\end{equation*}
Each coefficient has modulus at most one. For fixed $q$ each
primitive character induces at most one character modulo $q$.
The triangle inequality and $n=8P^3$ now give \eqref{gal} with $u$
in place of $v$. To pass to $v$, Euler summation with the second
derivative remainder gives
\begin{equation*}
 u(\beta)-v(\beta)\ll 1+P^2|\beta|+P^5|\beta|^2.
\end{equation*}
Indeed the integral of the absolute second derivative of $e(\beta t^3)$
is $O(P^2|\beta|+P^5|\beta|^2)$ on $[P,2P]$. Since $P^2Z_0=o(1)$, the squared error
integrates to $O(Z_0+P^{10}Z_0^5)=O(P^{-6/5-15s})$, as required.
\end{proof}

\begin{proof}[Proof of Proposition~\ref{mainarc}]
Write $\alpha=a/q+\beta$ and $V_W=q(1+W^3|\beta|)$.
For $W=Q,R$ we use the estimate of Ren~\cite[Theorem 1.1, (1.2)]{Ren}
\begin{equation}\label{ren}
 f_W(\alpha)\ll W\tau(q)^C L^C
 \left(V_W^{-1/2}+W^{-1/5}+(V_W/W)^{1/2}\right).
\end{equation}
Here $C$ is an absolute constant. Higher prime powers contribute $O(W^{1/2}\log^2 W)$
to the corresponding sum with the von Mangoldt function.

For $Z>0$ we also have
\begin{equation}\label{spacing}
 \int_{-Z}^Z|f_P(a/q+\beta)|^2\dd\beta
 \ll (Z+P^{-2})\sum_{p\sim P}(\log p)^2
 \ll P^{-1}L(1+P^2Z).
\end{equation}
To see this, take $\eta=\min(P^2,1/(2Z))$. The function
$(\sin(\pi\eta\beta)/(\pi\eta\beta))^2$ is bounded below by
$4/\pi^2$ on $[-Z,Z]$, has integral $1/\eta$ and has Fourier
transform supported on $[-\eta,\eta]$. Since distinct frequencies
$p^3$ are separated by at least $3P^2$, only the diagonal remains.

We first bound the outer parts of the arcs in absolute value.
For $q\le P^\rho$ and $Z_0\le Z\le Z_1$, we use \eqref{ren} for $f_Q$,
\eqref{spacing} for $f_P$ and the trivial bound $g\ll R$, obtaining
\begin{align*}
 \frac{P\,I(\{\alpha:Z\le\|\alpha-a/q\|\le2Z\})}{Q^2R^4}
 &\llp P^\e(1+P^2Z)\big((Q^3Z)^{-1}+Q^{-2/5}+P^\rho Q^2 Z\big)\\
 &\llp P^\e\left(P^{-1/100}+\frac{P^2}{Q^3}
       +P^{27/200}(P^{-3/10}+P^{\rho-73/200})\right).
\end{align*}
Here $P^2Z_1\le P^{27/200}$ and $Q^2Z_1\le P^{-73/200}$.
Summing over $O(P^{2\rho})$ fractions and $O(L)$ dyadic intervals
shows that $Z_0\le|\beta|\le Z_1$ contributes
$O(P^{-1/200}Y_0)$, on taking $\e$ sufficiently small.

For $|\beta|\le Z_0$ we have $P^2|\beta|=o(1)$ and, by \eqref{ren},
\begin{equation*}
 G(a/q+\beta)\ll Q^2R^4 L^C\tau(q)^C q^{-3}.
\end{equation*}
It follows from \eqref{spacing} that the contribution from $q>L^A$ is
\begin{equation*}
 \ll P^{-1}Q^2R^4 L^{C+1}\sum_{q>L^A}q^{-2}\tau(q)^C
 \ll Y_0 L^{C+1-A/2}\ll Y_0L^{-E}
\end{equation*}
if $A$ is sufficiently large.

Now let $q\le L^A$. For any $D>0$, Lemma~\ref{gall} with exponent $2D+2$,
\eqref{spacing} and Cauchy's inequality give
\begin{equation*}
 \int_{-Z_0}^{Z_0}|f_P(a/q+\beta)^2-C(q,a)^2v(\beta)^2|\dd\beta
 \ll_{A,D} P^{-1}L^{-D}.
\end{equation*}
This estimate also holds with $|f_P|^2$ and $|Cv|^2$. Integration by
parts gives $v(\beta)\ll P(1+P^3|\beta|)^{-1}$, so
\begin{equation*}
 \int_{|\beta|>L^{4A}/P^3}|v(\beta)|^2\dd\beta\ll P^{-1}L^{-4A}.
\end{equation*}
Using $G\ll Q^2R^4$ and summing over the $O(L^{2A})$ fractions
proves the first bound of \eqref{centralmass} for sufficiently large
$A$ and $D>2A+E$. In particular, for any fixed $E$ we may take
$A$ arbitrarily large in terms of $E$.

On $\mathfrak C_A$ the Siegel--Walfisz theorem~\cite[Corollary~5.29]{IK} and partial summation give, for any $D>0$,
\begin{equation*}
 \begin{aligned}
 f_P(a/q+\beta)&=C(q,a)v(\beta)+O_{A,D}(PL^{-D}),\\
 f_W(a/q+\beta)&=C(q,a)W+O_{A,D}(WL^{-D})\qquad(W=Q,R).
 \end{aligned}
\end{equation*}
Indeed $P^3|\beta|\le L^{4A}$ and $Q^3|\beta|\ll L^{4A}P^{-3/4+3s}$.
The total measure is $O(L^{6A}P^{-3})$, so the integrated errors are
$O_{A,D}(Y_0 L^{6A-D})$. Since $\int_\R|v|^2\ll P^{-1}$ and
$\sum_{q\ge1}\sstar_{a\bmod q}|C(q,a)|^8\ll1$, we obtain the second bound of
\eqref{centralmass}. Taking $D>6A+E$, completing the series by
\eqref{localtail} and extending the integral as above give
\begin{equation*}
 r(n;\Narc)=Q^2R^4\SSS(n)\int_\R v(\beta)^2e(-n\beta)\dd\beta
 +O_{s,E}(Y_0L^{-E})
\end{equation*}
on choosing $A>2E+2$ sufficiently large in terms of $E$.
Let $v_0(t)=\tfrac13 t^{-2/3}$ for $1\le t\le8$ and $v_0(t)=0$
otherwise. Changing variables in $v$ gives
$v(\beta)=P\widehat v_0(-P^3\beta)$. Since $n=8P^3$, Fourier inversion yields
\begin{equation*}
 P\int_\R v(\beta)^2e(-n\beta)\dd\beta
 =(v_0*v_0)(8)=\frac19\int_1^7\frac{\dd t}{(t(8-t))^{2/3}}=c_8 .
\end{equation*}
Together with \eqref{ss} this proves the proposition.
\end{proof}

\section{Mixed moments and the minor arcs}\label{local}
We now prove Proposition~\ref{minarc}. Put
\begin{equation}\label{XH}
 X=Q^3,\qquad H_0=Q^3P^{-2},\qquad \phi_h(x)=(x+h)^3-x^3.
\end{equation}
Only differences $h$ of order at most $H_0$ will occur. The identity
\begin{equation}\label{identity}
 \phi_{2k}(x)=6k(x+k)^2+2k^3
\end{equation}
will be used in two ways. For small values of $g$ we need a mean
square over $k$ and $x$. For large values of $g$ we shall keep the
phase $2k^3$ and use cancellation in $k$.

\subsection{Preliminary estimates}
We first give a version of the differencing estimate of
Vaughan~\cite{Va85}.
For each $h$, let $\mathcal I_h$ be an interval contained in $[W/2,3W]$.

\begin{lemma}\label{diffbasic}
Let $1\le J\ll W$, $|a_h|\le1$ and
\begin{equation*}
 \cD_{W,J}(\alpha)=\sum_{1\le h\le J}a_h
                 \sum_{x\in\mathcal I_h} e(\alpha\phi_h(x)).
\end{equation*}
Suppose that $(a,q)=1$, $1\le q\le 100JW$ and
$|q\alpha-a|\le (100JW)^{-1}$. Then
\begin{equation}\label{D}
 |\cD_{W,J}(\alpha)|\llp W^\e
 \left(JW^{1/2}+JW V^{-1/2}\right),\qquad
 V=q+JW^2|q\alpha-a|.
\end{equation}
The same bound holds with a fixed smooth factor $w(x/W)$ in the inner sum.
\end{lemma}

\begin{proof}
Apply Cauchy's inequality in $h$ and difference the inner sum in
$x$. Since $\phi_h(x+r)-\phi_h(x)=6hrx+3hr(h+r)$, summing a geometric
progression gives
\begin{align*}
 |\cD_{W,J}(\alpha)|^2
 &\ll J\left(JW+\sum_{h\le J}\sum_{1\le r\le 3W}
                      \min(W,\|6hr\alpha\|^{-1})\right)\\
 &\llp JW^\e\left(JW+\sum_{1\le i\le 18JW}
                         \min(W,\|i\alpha\|^{-1})\right).
\end{align*}
In the second line we used the divisor bound for the number of
factorizations $i=6hr$. For $q\nmid i$ we have
$|i(\alpha-a/q)|\le18/(100q)$, so $\|i\alpha\|\gg\|ia/q\|$. These terms
contribute $\ll (JW/q+1)q\log(2q)\ll JW\log(2W)$ to the last sum.
For $i=qj$ we have $\|i\alpha\|=j|q\alpha-a|$, so their contribution is
\begin{equation*}
 \ll\min\left(\frac{JW^2}{q},\frac{\log(2W)}{|q\alpha-a|}\right)
 \ll \frac{JW^2\log(2W)}{V}.
\end{equation*}
When $q\alpha=a$ we use only the first bound in the minimum.
This proves \eqref{D}. The last assertion follows by partial summation, since the estimate is
uniform in the intervals $\mathcal I_h$.
\end{proof}

Here and below write $S_W(\alpha)=\sum_{x\sim W}e(x^3\alpha)$, where $x$ runs over
integers. By the bound for $R_4(0)$ in the proof of
Lemma~\ref{rot:progression} and by \eqref{mixprog} with $h=1$,
\begin{equation}\label{hua}
 \int |S_W|^4\ll W^2(\log(2W))^6,\qquad
 \int |S_W|^8\ll W^5(\log(2W))^{100}\qquad(W\ge2).
\end{equation}

The following bounds will be used on the whole circle and on the
short intervals arising from an exceptional rational approximation.
\begin{lemma}
Let $R=Q^{5/6}$. We have
\begin{equation}\label{eight}
 \int |f_Q|^2 |g|^6\llp Q^{-1+\e}R^6,\qquad
 \int |f_Qg|^4\llp Q^{1+\e}R^4.
\end{equation}
For any interval $\mathcal I\subset\T$ of length at most $Q^{-1}$,
\begin{equation}\label{loc3}
 \int_{\mathcal I}|f_Q|^2|g|^4\llp Q^{-7/8+\e}R^4.
\end{equation}
\end{lemma}

\begin{proof}
Apply Lemma~\ref{rot:progression} with $h=1$, $W=Q=R^{6/5}$
and $j=1,2$, respectively. By orthogonality, the integrals in
\eqref{eight} count the corresponding pairs of representations,
with prime bases and weights bounded by $O(L^8)$. This proves
both estimates, with all logarithms absorbed in $Q^\e$.

For \eqref{loc3} take a lift of $\mathcal I$ to $\R$ with midpoint
$\alpha_0$ and length $\eta>0$. Its indicator is bounded by
$(\pi\sin t/(2t))^2$, where $t=\pi(\alpha-\alpha_0)/\eta$.
The Fourier transform of this majorant is $O(\eta)$ and vanishes
for $|\xi|>1/\eta$.
Expanding the fourth power and applying Robert and Sargos~\cite[Theorem~2, (5.2)]{RS}, we obtain, for $W=Q,R$,
\begin{align*}
 \int_{\mathcal I}|f_W|^4
 &\ll \eta L^4\#\{\mathbf x:x_i\sim W,\
         |x_1^3+x_2^3-x_3^3-x_4^3|\le2/\eta\}\\
 &\llp W^\e(\eta W^2+W)\llp W^{1+\e}.
\end{align*}
When $\eta\le2W^{-3}$ the trivial bound suffices.
For nonintegral $W$ one can apply the estimate to the sum with
parameter $\lfloor W\rfloor$. By $|a+b|^4\le8(|a|^4+|b|^4)$ the
possible extra term then costs $O(\eta L^4)$ in the final bound.
H\"older's inequality now gives
\begin{equation*}
 \int_{\mathcal I}|f_Q|^2|g|^4
 \le\left(\int|f_Q|^2|g|^6\right)^{1/2}
 \left(\int_{\mathcal I}|f_Q|^4\int_{\mathcal I}|g|^4\right)^{1/4}
 \llp Q^\e(R^6/Q)^{1/2}(QR)^{1/4}.
\end{equation*}
This is \eqref{loc3}.
\end{proof}

\subsection{Two estimates for differences of cubes}
Let $w$ be a fixed nonnegative smooth function supported on
$[1/2,3]$ with $w\ge1$ on $[1,2]$. For $1\le K\le5H_0$ put
\begin{equation}\label{defDL}
 D_K(\alpha)=\sum_{K\le k<2K}c_k\sum_{x\in\Z}
 w(x/P)e\big(\alpha\phi_{2k}(x)\big),\qquad |c_k|\le1.
\end{equation}
We use the following mean square when $g$ is small. Its order of
magnitude for $c_k=1$ is forced by the diagonal.

\begin{lemma}\label{kernel}
Uniformly for $1\le K\le5H_0$ and $|c_k|\le1$ we have
\begin{equation}\label{introK}
 \int_{\T}|D_K(\alpha) S_Q(\alpha)|^2\dd\alpha\llp P^{1+\e}KQ.
\end{equation}
\end{lemma}

For large values of $g$ we arrange that $h$ has a prime divisor in
a prescribed interval. The factorization $h=\ell j$ will give a
bilinear sum with a cubic phase. Throughout this section and the next
we take
\begin{equation*}
 \sigma=\frac s4,\qquad c_0=\frac{\rho}{40},\qquad
 \nu=\frac{c_0}2,\qquad
 \lambda=\frac{s}{40000},
 \qquad D_1=P^\lambda.
\end{equation*}
Let $\cL$ be the set of primes $\ell\sim D_1$ and put
\begin{equation}\label{weight}
 w_1(h)=\frac1{|\cL|}\sum_{\substack{\ell\in\cL\\\ell\mid h}}\ell.
\end{equation}
Then $w_1(0)\le2D_1$. For $0<|h|\le10H_0$ we have
$w_1(h)\ll_\lambda\log P$, since $h$ has $O_\lambda(1)$ prime
divisors exceeding $D_1$ and $|\cL|\gg D_1/\log D_1$. Define
\begin{equation}\label{Ddef}
 D(\gamma)=\sum_{\substack{1\le h\le 10H_0\\2\mid h}}
 w_1(h)(h/H_0)^{1/2}\sum_{x\in\Z}w(x/P)e(\gamma\phi_h(x)).
\end{equation}
Of the three bounds below, the last is needed only near the
point of balance in \eqref{balance}.

\begin{lemma}\label{mix}
Let $(b,q)=1$, $1\le q\le 1000PH_0$, $|q\gamma-b|\le(1000PH_0)^{-1}$
and $U=1+X|\gamma-b/q|$. Then
\begin{align}
 \frac{|D(\gamma)|}{PH_0}
 &\llp P^\e\big(P^{-1/2}+(qU)^{-1/2}\big),\label{dr}\\
 \frac{|D(\gamma)|}{PH_0}
 &\llp P^\e q^{-1/2}U^{-3/2}\qquad(qU\le P^{1-\sigma}).\label{db}
\end{align}
If $q\ge P^\nu$ and $qU\le P^{1-\sigma}$, then, with $c=\lambda/20$,
\begin{equation}\label{ds}
 \frac{|D(\gamma)|}{PH_0}\ll q^{-1/2}U P^{-c},
\end{equation}
unless there exists a reduced fraction $a/m$ with
\begin{equation}\label{exc}
 m\le P^{10\lambda},\qquad |b/q-a/m|\le P^{10\lambda}H_0^{-3}.
\end{equation}
\end{lemma}

We prove Lemma~\ref{mix} in Section~\ref{diff} and deduce
Lemma~\ref{kernel} from a fourth moment estimate in Sections~\ref{deep}
and~\ref{spec}.

\subsection{Reduction to pairs of primes}
We follow Vaughan~\cite[\S4]{Va86} in restricting the difference of
the two largest primes by a trigonometric majorant. For
$r=P^{1/1000}/X$, let
$\narc_r=\{\alpha\in\T:\operatorname{dist}(\alpha,\narc)\le r\}$.
Choose a nonnegative Schwartz function $\psi$ with $\int_\R\psi=1$
and $\operatorname{supp}\widehat\psi\subset[-1,1]$. Put
\begin{equation*}
 \Psi(\alpha)=X\sum_{j\in\Z}\psi(X(\alpha+j)),\qquad
 w_0=2\id_{\narc_r}*\Psi.
\end{equation*}
We have $\widehat\Psi(j)=\widehat\psi(j/X)$ and the mass of $\Psi$
outside $\|\alpha\|\le r$ is $O_A(P^{-A})$ for every $A>0$, since
$Xr=P^{1/1000}$. Hence, for large $P$,
\begin{equation}\label{wprops}
 \id_{\narc}\le w_0\le2,\qquad
 \widehat w_0(j)=0\quad (|j|>X),\qquad
 w_0(\alpha)\ll_A P^{-A}\quad(\alpha\notin\narc_{2r}).
\end{equation}

We first show that
\begin{equation}\label{kum}
 g(\alpha)\ll RP^{-c_0}\qquad(\alpha\in\narc_{2r}).
\end{equation}
Put $\xi=\rho/2$. If $q\le R^\xi$ and $|q\alpha-a|\le R^{-3+\xi}$,
then $q\le P^\rho$ and $|\alpha-a/q|+2r<Z_1$, contrary to
$\alpha\in\narc_{2r}$. By Kumchev~\cite[Theorem 2, (1.3)]{Kum}
with $k=3$, $\theta=1$, $x=R$ and his $\rho=\xi/6$, we have
\begin{equation*}
 g(\alpha)\llp R^{1+\e}(R^{-\xi/6}+R^{-\xi/2})+R^{1/2}L^2\ll RP^{-c_0},
\end{equation*}
since $R\ge P^{5/8}$.

For each $\ell\in\cL$, Cauchy's inequality gives
\begin{equation*}
 |f_P(\alpha)|^2\le\ell
 \sum_{a\bmod\ell}\left|\sum_{\substack{p\sim P\\p\equiv a\pmod\ell}}
             (\log p)e(\alpha p^3)\right|^2.
\end{equation*}
Averaging over $\ell$ and using \eqref{wprops}, we obtain
\begin{equation*}
 I(\narc)\le\sum_{p,p'\sim P}w_1(p'-p)(\log p)(\log p')
                       \widehat{Gw_0}(p^3-p'^3).
\end{equation*}
The frequencies of $G$ lie in $[-7Q^3-14R^3,7Q^3+14R^3]$. By
\eqref{wprops} those of $Gw_0$ have absolute value at most
$7Q^3+14R^3+X\le22X$. Consequently each contributing pair satisfies
\begin{equation*}
 3P^2|p'-p|\le |p'^3-p^3|\le22X,\qquad |p'-p|\le10H_0.
\end{equation*}
Put
\begin{align*}
 F(\alpha)&=\sum_{\substack{p,p'\sim P\\0<p'-p\le10H_0}}
 w_1(p'-p)(\log p)(\log p') e\big((p'^3-p^3)\alpha\big),\\
 J(\mathfrak B)&=\int_{\mathfrak B} F(\alpha)G(\alpha)w_0(\alpha)\dd\alpha.
\end{align*}
The two orders of a pair of distinct primes give conjugate
contributions. Separating the diagonal therefore yields
\begin{equation}\label{pairineq}
 I(\narc)\ll D_1PL I_0+|J(\T)|,\qquad
 I_0\llp Q^{1+\e}R^2,
\end{equation}
where we used \eqref{triple}. This explains the small increment $s$
in \eqref{sizes}. In fact
\begin{equation*}
 \frac{D_1PL I_0}{Y_0}
 \llp P^{\lambda+\e}\frac{P^2}{QR^2}
 =P^{\lambda-8s/3+\e}\ll P^{-s}.
\end{equation*}
The restriction on $p'-p$ was obtained on the whole circle.
We can now split $J(\T)$ according to the size of $g$. The small values cost a factor $P^{1/8-s/2}/B$
relative to $Y_0$. For the large values the corresponding factor
in the squared estimate is $P^{-1/2+s/8}B^4$ away from rationals
of small denominator. Both save a power of $P$ with the following choice.

\subsection{Small values of \texorpdfstring{$g$}{g}}
Let $B=P^{1/8-s/4}$ and write
$\mathfrak B_1=\{\alpha\in\T:|g(\alpha)|\le R/B\}$.
We claim that
\begin{equation}\label{primeK}
 \int |Ff_Q|^2\llp P^{1+\e}H_0Q.
\end{equation}
Let $F_K$ denote the part of $F$ with $p'-p=2k$, $K\le k<2K$.
By orthogonality, $\int |F_K f_Q|^2$ counts the solutions of
\begin{equation*}
 \phi_{2k_1}(x_1)+z_1^3=\phi_{2k_2}(x_2)+z_2^3
\end{equation*}
with $x_i,x_i+2k_i\sim P$, $z_i\sim Q$ prime and weights
$O_\e(P^\e)$. Dropping the primality conditions and the upper bounds
on $x_i+2k_i$, we have, by Lemma~\ref{kernel} with $c_k=1$,
\begin{equation*}
 \int |F_K f_Q|^2\llp P^\e\int |D_K S_Q|^2\llp P^{1+\e}KQ.
\end{equation*}
The triangle inequality in $L^2$ and $\sum_{K\le5H_0}K^{1/2}\ll H_0^{1/2}$
for dyadic $K$ give \eqref{primeK}. By Cauchy's inequality and
\eqref{eight},
\begin{align}
 |J(\mathfrak B_1)|
 &\ll \frac RB\left(\int |Ff_Q|^2\right)^{1/2}
             \left(\int |f_Q|^2|g|^6\right)^{1/2}\notag\\
 &\llp P^\e\frac{(PH_0)^{1/2}R^4}B
 =P^{-1-s/4+\e}Q^2R^4.\label{small}
\end{align}

\subsection{Large values of \texorpdfstring{$g$}{g}}
By \eqref{wprops} we need only consider $\narc_{2r}\setminus\mathfrak B_1$.
For a power of two $V$ let
\begin{equation*}
 E=\{\alpha\in\narc_{2r}: |g(\alpha)|>R/B,\
                  QR/(2V)<|f_Q(\alpha)g(\alpha)|\le QR/V\}.
\end{equation*}
By \eqref{kum} and $f_Q\ll Q$, we may suppose $P^{c_0/2}\le V\le P^{10}$.
Indeed, the part with $|f_Qg|\le QRP^{-10}$ contributes
$O(P^{-10})$ to $J(\T)$ by the trivial bounds for $F$ and $g$.
For the rest of this section write
\begin{equation*}
 v=Gw_0\id_E,\qquad M_j=\int v^j\quad(j=1,2),\qquad Z=R^4/Q.
\end{equation*}
Since $G\le (B/R)^2|f_Q|^2|g|^6$ and
$G^2\le (QR/V)^2 |f_Q|^2|g|^6$ on $E$, we can bound $M_1,M_2$
using the first estimate in \eqref{eight}. The second gives
$|E|\le(2V/(QR))^4\int|f_Qg|^4$. Thus
\begin{equation}\label{v2}
 M_1\llp P^\e ZB^2,\quad M_1\le2I_0,\quad
 |E|\llp P^\e X^{-1}V^4,\quad M_2\llp P^\e XZ^2 V^{-2}.
\end{equation}

We now apply Cauchy's inequality to the pairs of primes, as in
the argument of Zhao~\cite{Zhao} described by
Kawada~\cite[\S6, after (13)]{Kaw20}.
Write $J(E)$ as a weighted sum of $\widehat v(-\phi_h(p))$
with $h=p'-p$.
Use the weights $w_1(h)(H_0/h)^{1/2}$ in the first factor in
Cauchy's inequality. Their sum over $1\le h\le10H_0$ is
$\llp H_0P^\e$. In the second factor we can now drop both primality
conditions, retaining $2\mid h$. This gives
\begin{equation}\label{outer}
\begin{aligned}
 |J(E)|^2
 &\llp P^{1+\e}H_0\sum_{\substack{h\le10H_0\\2\mid h}}
 w_1(h)(h/H_0)^{1/2}\sum_x w(x/P)|\widehat v(\phi_h(x))|^2\\
 &\llp P^\e(PH_0)^2
 \iint v(\alpha)v(\beta)\frac{|D(\alpha-\beta)|}{PH_0}
 \dd\alpha\dd\beta.
\end{aligned}
\end{equation}
Here $v$ is real, so $|\widehat v(-j)|=|\widehat v(j)|$.
The last step follows by expanding the square and using \eqref{Ddef}.
By \eqref{XH}, $PH_0Z=P^{-1}Q^2R^4$. It suffices to bound the double integral
by $O(Z^2P^{-\delta_1})$ for some $\delta_1>0$.

For each $\gamma=\alpha-\beta$ choose an approximant $b/q$ as in
Lemma~\ref{mix} by Dirichlet's theorem, taking the least admissible
denominator. By \eqref{dr} and \eqref{v2}, the part with
$qU>P^{1-\sigma}$ is
\begin{equation*}
 \llp P^{-1/2+\sigma/2+\e}M_1^2
 \llp P^{-1/2+s/8+\e}Z^2 B^4
 =Z^2P^{-7s/8+\e}.
\end{equation*}

\subsection{Pairs near a rational number}
On $qU\le P^{1-\sigma}$ we use two different bounds for the mass
of pairs. The first exploits the sum over all residues $b$ modulo $q$.
The second uses only $|E|$ and $M_2$.
Write $\mathcal J(D_0,U_0)$ for the integral of $v(\alpha)v(\beta)$
over the pairs in this range with
$D_0\le q<2D_0$ and $U_0\le U<2U_0$. We have
\begin{align}
 \mathcal J(D_0,U_0)&\llp P^\e\frac{U_0}X(D_0 M_2+D_0^2I_0^2),\label{rama}\\
 \mathcal J(D_0,U_0)&\le M_1^2\le |E|M_2\llp P^\e Z^2V^2.\label{cover}
\end{align}
Indeed, let
\begin{equation*}
 \mathcal K(\gamma)=\sum_{D_0\le q<2D_0}\ \sum_{b\bmod q}
             \id_{\|\gamma-b/q\|\le 2U_0/X}.
\end{equation*}
Then $\widehat{\mathcal K}(0)\ll D_0^2U_0/X$. For $j\ne0$,
\begin{equation*}
 |\widehat{\mathcal K}(j)|
 \ll\min(U_0/X,|j|^{-1})\sum_{\substack{D_0\le q<2D_0\\q\mid j}}q
 \llp P^\e D_0U_0/X.
\end{equation*}
For the last inequality use $\tau(|j|)\ll_\eta |j|^\eta$,
splitting at $|j|=X/U_0$ and using the factor $|j|^{-1}$ above
this point. Since $v\ge0$, \eqref{rama} follows from Parseval's identity and
\begin{equation*}
 \mathcal J(D_0,U_0)\le\iint v(\alpha)v(\beta)\mathcal K(\alpha-\beta)
 \dd\alpha\dd\beta
 =\sum_{j\in\Z}\widehat{\mathcal K}(j)|\widehat v(j)|^2.
\end{equation*}

Multiplying \eqref{rama} by the bound in \eqref{db} and recalling
that $I_0\llp Q^{1/3+\e}Z$, we see that the term involving $I_0^2$
contributes
\begin{equation*}
 \llp \frac{P^\e D_0^{3/2} I_0^2}{U_0^{1/2} X}
 \llp Z^2P^{3/2+\e}Q^{-7/3}\ll Z^2P^{-1/5}.
\end{equation*}
Taking the better of \eqref{rama} and \eqref{cover} for the other term
gives
\begin{equation}\label{balance}
 \llp P^\e Z^2U_0^{-1/2}
 \min\left\{\frac{D_0^{1/2}}{V^2},\frac{V^2}{D_0^{1/2}}\right\}.
\end{equation}
The minimum in \eqref{balance} is at most one, with equality
at $D_0=V^4$.
Let $c=\lambda/20$ as in Lemma~\ref{mix}. For $D_0<P^{c_0}$ the first
term in the minimum is at most $P^{-c_0/2}$ by $V\ge P^{c_0/2}$.
For $U_0>P^{c/5}$ we have
$U_0^{-1/2}<P^{-c/10}$. In the remaining case $q\ge P^\nu$ and
$U_0\le P^{c/5}$. Unless \eqref{exc} holds, we may replace \eqref{db}
by \eqref{ds}, gaining a factor $P^{-c}U_0^{5/2}\le P^{-c/2}$.

It remains to bound those pairs for which \eqref{exc} holds and
$q\ge P^\nu$. Here the separation of distinct fractions forces $q$
to be large, while \eqref{exc} confines $\beta$ to a small set for
each $\alpha$.
Since $10\lambda<\nu$, $a/m\ne b/q$. Thus
\begin{equation*}
 \frac1{qm}\le |b/q-a/m|\le P^{10\lambda}H_0^{-3},
 \qquad q\ge H_0^3P^{-20\lambda}.
\end{equation*}
Also $|\gamma-b/q|\le P/X\le H_0^{-3}$. For fixed $\alpha$, the
possible $\beta$ lie in $O(P^{20\lambda})$ intervals of length
$O(P^{10\lambda}H_0^{-3})$. Since $QP^{10\lambda}H_0^{-3}=P^{10\lambda-8s}=o(1)$,
\eqref{loc3} bounds the integral of $v(\beta)$ over their union by
\begin{equation*}
 \llp P^{20\lambda+\e}Q^{-7/8}R^4=P^{20\lambda+\e}Q^{1/8}Z.
\end{equation*}
By \eqref{db} and \eqref{pairineq} the contribution of these pairs is
\begin{equation*}
 \llp P^{30\lambda+\e}H_0^{-3/2}I_0 Q^{1/8}Z
 \llp Z^2P^{30\lambda+\e}H_0^{-3/2}Q^{11/24}\ll Z^2P^{-1/40},
\end{equation*}
since $H_0^{-3/2}Q^{11/24}=P^{-1/32-97s/24}$.
Summing over $D_0,U_0$ and then over $V$ in \eqref{outer}, we obtain
Proposition~\ref{minarc} from \eqref{pairineq} and \eqref{small}.
We may take $\delta=\lambda/1000$ for sufficiently small $\e$.

\section{A bilinear estimate}\label{diff}

We prove Lemma~\ref{mix}. Poisson summation in $x$ will leave a
quadratic Gauss sum and a cubic phase in $h$. We first record the
identities for Gauss sums used here and in Section~\ref{deep}. Write
\begin{equation*}
 G_l(A,j)=\sum_{z\bmod l}e_l(Az^2+jz),\qquad G_l(A)=G_l(A,0).
\end{equation*}
If $d=(A,l)$, then $G_l(A)=dG_{l/d}(A/d)$. For $(A,l)=1$ we have
\begin{equation}\label{gauss}
 |G_l(A)|^2=
 \begin{cases}
 l& 2\nmid l,\\
 0& l\equiv2\pmod4,\\
 2l& 4\mid l,
 \end{cases}
 \qquad
 G_l(A)=\left(\frac A l\right)G_l(1)\quad(2\nmid l).
\end{equation}
Indeed, squaring and differencing gives
$|G_l(A)|^2=l\sum_{h\bmod l,\ l\mid 2h}e_l(Ah^2)$.
The character identity follows by counting square roots at odd primes,
then by $G_{p^a}(A)=pG_{p^{a-2}}(A)$ for $a\ge2$, obtained by summing
over the last digit, and by the Chinese remainder theorem. We shall also use
\begin{equation*}
 G_{uv}(A)=G_u(Av)G_v(Au)\quad ((u,v)=1),\qquad
 G_{2^a}(A)=G_{2^a}(B)\quad (A\equiv B\bmod 8,\ 2\nmid A).
\end{equation*}

For the last identity observe that $A/B\equiv1\bmod8$ is a square
modulo every power of two.

\subsection{Poisson summation}
The estimate \eqref{dr} follows from Lemma~\ref{diffbasic} with
$W=P$, $J=10H_0$ and the bound for $w_1(h)$ following \eqref{weight}.
Write $\gamma=b/q+\beta$ and suppose $qU\le P^{1-\sigma}$.
Since $\phi_h(x)=3h(x+h/2)^2+h^3/4$ and $2\mid h$, Poisson summation
modulo $q$ gives
\begin{equation}\label{pois}
 \sum_x w(x/P)e(\gamma\phi_h(x))
 =\frac{G_q(3bh)}q e\left(\frac{bh^3}{4q}\right)I_h+O_A(P^{-A}),
\end{equation}
where $I_h=\int_\R w(t/P)e(\beta\phi_h(t))\dd t$.
Indeed, on writing $t=Pu$, the derivative of $\beta\phi_h(Pu)$
is $O(U)$, whereas the nonzero frequencies satisfy
$|j|P/q\ge |j|P^\sigma U$. Repeated integration by parts
in the scaled variable gives a summable bound
$O_A(P^{-A}|j|^{-2})$ for their contributions. In the zero frequency
integral the derivative has modulus $\asymp (U-1)h/H_0$ on the support
when $\beta\ne0$. When $(U-1)h/H_0>1$, the second derivative is of the
same order as the first and all higher derivatives vanish. Repeated
integration by parts therefore gives the first estimate below.
For smaller values the trivial estimate suffices. For the second
we differentiate under the integral sign and use
$|\beta\,\partial_h\phi_h(t)|\ll U/H_0$. Thus
\begin{equation}\label{Ih}
 I_h\ll_A P(1+(U-1)h/H_0)^{-A},\qquad
 \frac{\partial I_h}{\partial h}\ll PU/H_0.
\end{equation}
By \eqref{gauss},
\begin{equation*}
 |G_q(3bh)|\ll q^{1/2}(q,h)^{1/2},\qquad
 \sum_{h\le Y}(q,h)^{1/2}\le Y\sum_{d\mid q}d^{-1/2}.
\end{equation*}
It follows from \eqref{pois} and \eqref{Ih} that
\begin{equation*}
 \frac{|D(\gamma)|}{PH_0}
 \llp \frac{P^\e}{q^{1/2}}
 \sum_{\substack{Y\le 10H_0\\Y\ \dyadic}}
 \frac{(Y/H_0)^{3/2}}{(1+(U-1)Y/H_0)^3}
 \llp P^\e q^{-1/2}U^{-3/2}.
\end{equation*}
This proves \eqref{db}.

\subsection{The sum over \texorpdfstring{$h$}{h}}
Continue to assume $qU\le P^{1-\sigma}$. Suppose also that
$q\ge P^\nu$ and that \eqref{exc} fails. We retain the phase in
\eqref{pois} in order to save a power of $P$ when $U$ is small.
Since
\begin{equation*}
 \sup_{1\le h\le10H_0}|(h/H_0)^{1/2}I_h|
 +\int_1^{10H_0}\left|\frac{\partial}{\partial h}
              \big((h/H_0)^{1/2}I_h\big)\right|\dd h\ll PU,
\end{equation*}
partial summation reduces \eqref{ds} to
\begin{equation}\label{osc}
 \sum_{\substack{h\le J\\2\mid h}}w_1(h)
 \frac{G_q(3bh)}{\sqrt q}e\left(\frac{bh^3}{4q}\right)
 \ll H_0P^{-c}\qquad(1\le J\le10H_0).
\end{equation}
Insert \eqref{weight} and write $h=\ell j$.
The primes $\ell\mid q$ contribute at most
\begin{equation*}
 \frac{1}{|\cL|}\sum_{\substack{\ell\in\cL\\\ell\mid q}}\ell^{3/2}
 \sum_{j\le J/\ell}(q,j)^{1/2}
 \llp H_0P^\e D_1^{-1/2},
\end{equation*}
since $|\cL|\gg D_1/\log D_1$ and there are $O_\lambda(1)$ such primes.

For the other primes put $d=(j,q)$, $j=dt$ and $m=q/d$. The terms
with $d>D_1$ contribute
\begin{equation*}
 \ll H_0\sum_{\substack{d\mid q\\d>D_1}}d^{-1/2}
 \llp H_0P^\e D_1^{-1/2}.
\end{equation*}
For $d\le D_1$ we have
\begin{equation*}
 G_q(3bh)=dg_0G_{m'}((3/g_0)b\ell t),\qquad
 g_0=(3,m),\quad m'=m/g_0,\quad (\ell t,m)=1.
\end{equation*}
Let $u$ be the odd part of $m'$ and put $\chi(z)=(\frac zu)$.
On fixing $\ell,t$ modulo $8$, it follows from \eqref{gauss} that
\begin{equation*}
 q^{-1/2}G_q(3bh)=\kappa\chi(\ell)\chi(t),\qquad
 |\kappa|\ll\sqrt d,
\end{equation*}
where $\kappa$ is independent of $\ell,t$ in these classes.

Put $L_1=H_0/(dD_1)$. For each $d$ and each pair of residue classes
it remains to estimate
\begin{equation*}
 \mathcal B_d=\sum_{1\le t\le10L_1} b_t
 \sum_{\substack{\ell\in\cL\\d\ell t\le J}}a_\ell
 e\left(\frac{bd^3\ell^3t^3}{4q}\right),\qquad
 |a_\ell|\le\frac{2D_1}{|\cL|},\quad |b_t|\le1.
\end{equation*}
The coprimality and residue class conditions on $t$ are included
in $b_t$ and those on $\ell$ in $a_\ell$. Apply Cauchy's inequality
in $t$, placing $b_t$ in the first factor. Expanding the square in
the second factor gives
\begin{equation}\label{bilcs}
 |\mathcal B_d|^2\ll
 \frac{L_1^2 D_1^2}{|\cL|}
 + L_1D_1^2\max_{\substack{\ell_1,\ell_2\in\cL\\\ell_1\ne\ell_2}}
 \max_{J_1\le10L_1}\left|\sum_{1\le t\le J_1}
          e\left(\frac{bd^3(\ell_1^3-\ell_2^3)t^3}{4q}\right)\right|.
\end{equation}
Here the first term comes from $\ell_1=\ell_2$. For
$\ell_1\ne\ell_2$ only the two inequalities $d\ell_i t\le J$
remain, so the inner sum runs over all integers in an initial interval.

Let $\Delta=\ell_1^3-\ell_2^3\ne0$ and $\gamma_0=bd^3\Delta/(4q)$.
Choose a reduced fraction $a'/q'$ with
\begin{equation*}
 1\le q'\le L_1^3P^{-\lambda},\qquad
 |q'\gamma_0-a'|\le P^\lambda L_1^{-3}.
\end{equation*}
If $q'<P^\lambda$, we would have
\begin{equation*}
 |q'd^3\Delta|\le 8P^{7\lambda},\qquad
 \left|\frac bq-\frac{4a'}{q'd^3\Delta}\right|
 \le\frac{4P^{4\lambda}}{q'|\Delta|H_0^3},
\end{equation*}
which would give \eqref{exc} upon reduction of the fraction.
Thus $q'\ge P^\lambda$, and $|\gamma_0-a'/q'|\le(q')^{-2}$ by
the choice of the approximant. By Weyl's inequality~\cite[Lemma 2.4]{Vaughan}, uniformly for
$1\le J_1\le10L_1$,
\begin{align*}
 \left|\sum_{t\le J_1}e(\gamma_0 t^3)\right|
 &\llp J_1^\e\left(J_1^4/q'+J_1^3+J_1q'\right)^{1/4}\\
 &\llp L_1^{1+\e}(P^{-\lambda}+L_1^{-1})^{1/4}
 \ll L_1 P^{-\lambda/5},
\end{align*}
where $L_1\ge H_0/D_1^2$. By \eqref{bilcs},
$\mathcal B_d\ll L_1D_1P^{-\lambda/10}$. Thus
\begin{equation*}
 \sum_{\substack{d\mid q\\d\le D_1}}\sqrt d\,|\mathcal B_d|
 \ll H_0P^{-\lambda/10}\sum_{d\mid q}d^{-1/2}\ll H_0P^{-\lambda/20}.
\end{equation*}
This proves \eqref{osc} and completes the proof of Lemma~\ref{mix}.

\section{A fourth moment estimate for differences of cubes}\label{deep}

We return to the mixed mean value \eqref{introK}. The fourth moment
of $D_K$ over the whole circle is too large for a direct application
of Cauchy's inequality. Indeed, when $c_k=1$, an interval of length
$\gg (P^2K)^{-1}$ about zero already contributes $\gg P^2K^3$.
We shall isolate the arcs about rationals of small denominator and
retain the cubic sum $S_Q$ on these arcs.

With $D_K$ as in \eqref{defDL}, put $X_K=P^2K$, $\mathcal Q=P\sqrt K$ and
\begin{equation*}
 \mathfrak m_K=\{\gamma\in\T:q+X_K|q\gamma-a|>P^{9/10}
                  \text{ for all reduced fractions }a/q\}.
\end{equation*}

On this set we have the following fourth moment estimate.
\begin{lemma}\label{four}
Uniformly for $1\le K\le 5H_0$ and $|c_k|\le1$, we have
\begin{equation}\label{fourthbound}
 \int_{\mathfrak m_K}|D_K(\gamma)|^4\dd\gamma\llp P^{2+\e}K^2.
\end{equation}
\end{lemma}

\begin{proof}[Proof of Lemma~\ref{kernel} assuming Lemma~\ref{four}]
On $\mathfrak m_K$ we use \eqref{fourthbound} and \eqref{hua} to obtain
\begin{equation*}
 \int_{\mathfrak m_K}|D_K|^2|S_Q|^2
 \le\left(\int_{\mathfrak m_K}|D_K|^4\right)^{1/2}
     \left(\int |S_Q|^4\right)^{1/2}\llp P^{1+\e}KQ.
\end{equation*}
If $\gamma=a/q+\beta$ with $q(1+X_K|\beta|)\le P^{9/10}$, then
$|q\beta|\le P^{-11/10}/K$. By Lemma~\ref{diffbasic} with
$W=P$, $J=4K$ we have
\begin{equation*}
 |D_K(a/q+\beta)|\llp P^{1+\e}K\big(q(1+X_K|\beta|)\big)^{-1/2}.
\end{equation*}
We can now sum over the numerators before estimating $S_Q$. For
fixed $\beta$, orthogonality and the divisor bound give
\begin{align*}
 \sum_{q\le P}\frac1q\sum_{a\bmod q}|S_Q(a/q+\beta)|^2
 &\le \sum_{z_1,z_2\sim Q}\sum_{\substack{q\le P\\q\mid z_1^3-z_2^3}}1\\
 &\llp PQ+P^\e Q^2.
\end{align*}
Here $PQ$ accounts for $z_1=z_2$. Thus
\begin{equation*}
 \int_{\T\setminus\mathfrak m_K}|D_K|^2 |S_Q|^2
 \llp P^{2+\e}K^2(PQ+Q^2)
 \int_{|\beta|\le P^{9/10}/X_K}\frac{\dd\beta}{1+X_K|\beta|}
 \llp P^{1+\e}KQ.\qedhere
\end{equation*}
\end{proof}

In the proof of Lemma~\ref{four} we shall complete the four quadratic
sums in $D_K^2\overline{D_K}^2$. Their Gauss sums combine to give
Kloosterman sums
\begin{equation*}
 S(m,h;l)=\sstar_{a\bmod l}e_l(ma+h\bar a),
\end{equation*}
where $\bar a$ is the inverse of $a$ modulo $l$. The first index will
be fixed by the four shifts $k_i$, whereas the second varies with the
four dual frequencies. We therefore need a bound that treats the
indices asymmetrically. We state it here and prove it in
Section~\ref{spec}. Write $\theta=7/64$. The positive parameters
$M,N,B,C$ below and their reciprocals are bounded by fixed powers of $P$.

\begin{lemma}\label{spectral}
Let $\chi$ be an even Dirichlet character modulo $N$ of odd squarefree
conductor, with $\chi^2$ principal. Suppose that $M=|m|\ge1$, $B,C\ge1/2$ and
$\sqrt{MB/N}\ll C$. For $|h|\asymp B$ let $W_h$ be smooth functions
supported in a fixed compact subinterval of $(0,\infty)$, with
$\|W_h^{(j)}\|_\infty\ll_j b_h$ for $j\ge0$ and $b_h\ge0$. Then
\begin{align}
 &\sum_{(l,N)=1}\frac{\chi(l)}{l}
 \sum_{|h|\asymp B} W_h(l/C)S(m,h\bar N;l)\notag\\
 &\hspace{10mm}\llp P^\e\sqrt N
 \left(1+\frac MN\right)^{1/2}
 \left(1+\frac BN\right)^{1/2}
 \left(1+\frac{C^2 M}{N^2}\right)^\theta
 \left(\sum_h b_h^2\right)^{1/2}.\label{spectralbound}
\end{align}
\end{lemma}

\subsection{Decomposition of the fourth moment}
We prove Lemma~\ref{four} in the remainder of this section.
We may take $0<\e<1/100$. In intermediate estimates we use
smaller positive exponents as needed to absorb the logarithmic factors.
For $\gamma\in\mathfrak m_K$, Dirichlet's theorem gives
$\gamma=a/q+\beta$ with $(a,q)=1$, $q\le\mathcal Q$ and
$|q\beta|\le\mathcal Q^{-1}$. Since $X_K=\mathcal Q^2$, a dyadic
subdivision gives ranges
\begin{equation*}
 q\asymp D,\qquad 1+X_K|\beta|\asymp U,\qquad
 Y=DU,\qquad P^{9/10}\ll Y\ll\mathcal Q.
\end{equation*}
It suffices to prove, for each such pair $D,U$, that
\begin{equation}\label{block}
 \sum_q W_1(q/D)\sstar_{a\bmod q}
 \int_\R W_2(X_K\beta/U)|D_K(a/q+\beta)|^4\dd\beta
 \llp P^{2+\e}K^2,
\end{equation}
where $W_1,W_2$ are fixed smooth nonnegative majorants of the
intervals in the scaled variables. We take $W_1$ supported on
$t\asymp1$. The support of $W_2$ lies in $|t|\asymp1$ for $U>1$
and in $|t|\ll1$ for $U=1$.

For each $q$, write $d=(6k,q)$ and $6k/d=2^v b^*$ with $b^*$ odd.
Before raising to the fourth power we group the shifts by
\begin{equation*}
 d,\qquad v\bmod 2,\qquad b^*\bmod 8.
\end{equation*}
The first condition gives a common modulus for the four quadratic
sums. The other two make the character arising from their product
even and of odd conductor. By H\"older's inequality the cost of
the subdivision is at most $(8\tau(q))^3$. We bound this by
$O_\e(P^\e)$ before expanding any fourth power. In particular,
no divisor weight in $q$ will enter the sum over moduli. Write
\begin{equation}\label{split}
 q=dl,\qquad u=\frac d{(6,d)},\qquad k=ur,\qquad
 b=\frac{6k}{d}=\frac{6r}{(6,d)},\qquad (b,l)=1.
\end{equation}
Thus $d\le12K$ and $r,b\asymp A=K/d$. At this stage the individual
fourth powers are nonnegative, so we may relax $(a,dl)=1$ to $(a,l)=1$.
Each reduced class modulo $l$ now has exactly $d$ lifts.

Put $\epsilon_1=\epsilon_2=1$ and $\epsilon_3=\epsilon_4=-1$.
By \eqref{identity}, the constant term in the phase after translation is
$m_0=2\sum_{i=1}^4\epsilon_i k_i^3$.
We first dispose of the tuples with $m_0=0$. For fixed $d$ their
number is at most
\begin{equation*}
 \#\{\mathbf r:r_i\asymp A,\ r_1^3+r_2^3=r_3^3+r_4^3\}
 \llp P^\e A^2,
\end{equation*}
by the fourth moment in \eqref{hua}, splitting the range into a
bounded number of dyadic intervals and using the trivial bound for
bounded $A$. For this $d$ the enlarged
arcs have bounded overlap. Indeed, multiplication by $d$ sends
each centre $a/(dl)$ to a reduced fraction $a/l$ modulo one, so
coincident centres must have the same $l$ and the same $a\bmod dl$.
The distance between distinct centres is at least
$1/(dll')\gg d/D^2$, while $U/X_K\ll 1/(D\mathcal Q)$.
By \eqref{identity}, orthogonality and the divisor bound for
representations as a sum of two squares,
\begin{equation*}
 \int\left|\sum_x w(x/P)e(\gamma\phi_{2k}(x))\right|^4\dd\gamma
 \ll \int\left|\sum_{1\le y\le4P}e(\gamma y^2)\right|^4\dd\gamma
 \llp P^{2+\e}.
\end{equation*}
By H\"older's inequality the contribution from $m_0=0$ is
$\llp P^{2+\e}\sum_{d\le12K}(K/d)^2\llp P^{2+\e}K^2$.

\subsection{Poisson summation in four variables}
Suppose henceforth that $m_0\ne0$. Since $d\mid6k_i$, the only
factor depending on the choice of lift of $a\bmod l$ comes from
$m_0$. Summing over these lifts gives
\begin{equation*}
 \sum_{j=0}^{d-1}e_{dl}(m_0(a+jl))
 =\begin{cases}
  d e_l(ma)& d\mid m_0,\quad m=m_0/d,\\
  0& d\nmid m_0.
 \end{cases}
\end{equation*}
For $d\mid m_0$ put $b_i=6k_i/d$ and
\begin{equation*}
 I_i(j)=\int_\R w\left(\frac{x-k_i}P\right)
            e(6\epsilon_i k_i\beta x^2-jx/l)\dd x.
\end{equation*}
Translate by $k_i$ in \eqref{identity} and apply Poisson summation
modulo $l$ (see~\cite[Lemma 3.5]{Jones}). Apart from the factor
$c_{k_1}c_{k_2}\overline{c_{k_3}c_{k_4}}$ and the two smooth weights
in \eqref{block}, the integrand for this tuple, summed over $a$, is
\begin{equation}\label{poissonfour}
\begin{aligned}
 &\frac{d}{l^2}e(m_0\beta)\sum_{\mathbf j\in\Z^4}
 \mathcal G_l(\mathbf j)\prod_{i=1}^4 I_i(j_i),\\
 &\mathcal G_l(\mathbf j)=\frac1{l^2}\sstar_{a\bmod l}e_l(ma)
       \prod_{i=1}^4 G_l(\epsilon_i b_i a,j_i).
\end{aligned}
\end{equation}
On putting $x=k_i+Pt$ the second derivative of the phase is
$12\epsilon_i k_i\beta P^2$, of absolute value $\asymp U$ for $U>1$.
By~\cite[Theorem 5.3, (5.2)]{Jones} and the trivial bound for $U=1$,
\begin{equation*}
 I_i(j)\ll PU^{-1/2}.
\end{equation*}
Put $\eta=\e/100$. In the variable $t$, the linear term has frequency
$jP/l$, whereas the derivative of the quadratic part is $O(U)$. Since
$lU/P\asymp Y/(Pd)$, repeated integration by parts~\cite[Theorem 5.1]{Jones} restricts the sum to
\begin{equation}\label{Jrange}
 |j_i|\le P^\eta J,\qquad
 J=1+\frac{Y}{Pd}\ll1+\frac{\sqrt K}{d}\ll\sqrt A,
\end{equation}
with an error $O_E(P^{-E})$ for every $E>0$. Indeed, outside
this range $|j|P/l\gg P^\eta U$, so for each integer $a\ge2$ we have
\begin{equation*}
 \sum_{|j|>P^\eta J}|I_i(j)|
 \ll_a P(l/P)^a(P^\eta J)^{1-a}
 \ll_a PJ P^{-(a-1)\eta}.
\end{equation*}
Here $l/P\ll J$. The full absolute sum for each other coordinate
is $\ll P^{1+\eta}J$. All the other factors have at most polynomial
growth, so it suffices to take $a$ large in terms of $E$ and $\eta$.

It is important to keep the weights smooth as $l$ varies.
Differentiating the term $e(-jx/l)$ with $\beta$ fixed could cost
a factor of order $U$. Instead put $\tau=q^2\beta$ in
\eqref{block}. For fixed $\tau$, the substitution $x=lz$ gives
\begin{equation}\label{deriv}
 I_i(j)=l\int_\R w\left(\frac{lz-k_i}{P}\right)
        e\left(\frac{6\epsilon_i k_i\tau z^2}{d^2}-jz\right)\dd z.
\end{equation}
The phase is now independent of $l$. As $lz\asymp P$ on the support,
each application of $l\partial_l$ leaves a finite sum of integrals
with the same phase and uniformly smooth amplitudes after rescaling.
The second derivative estimate therefore gives
$(l\partial_l)^a I_i(j)\ll_a PU^{-1/2}$ for every integer $a\ge0$.
Also
\begin{equation*}
 |m_0\beta|\ll K^3 U/X_K\ll K^3/\mathcal Q=K^{5/2}/P\ll1,
 \qquad |\tau|\ll D^2U/X_K,\qquad \dd\beta=(dl)^{-2}\dd\tau.
\end{equation*}
It follows that all the remaining smooth factors have bounded
derivatives in $l/(D/d)$ after their respective sizes are divided out.

\subsection{Evaluation of the complete sums}
For fixed $b_1,\ldots,b_4$ put
\begin{equation*}
 F_0=b_1b_2b_3b_4,\qquad
 h(\mathbf z)=-\sum_{i=1}^4\epsilon_i\frac{F_0}{b_i}z_i^2.
\end{equation*}
Recall that $(F_0,l)=1$. Write $b_i=2^{v_i}b_i^*$ with $b_i^*$ odd.
Since $v_i\equiv v_1\pmod2$ and $b_i^*\equiv b_1^*\pmod8$, we have
\begin{equation*}
 F_0=2^{2a_0}F_1,\qquad 2a_0=\sum_{i=1}^4 v_i,\qquad
 F_1=\prod_{i=1}^4 b_i^*\equiv1\pmod8.
\end{equation*}
In particular, for odd $l$ we have
$(\frac{F_0}{l})=(\frac{l}{F_1})$ by quadratic reciprocity.
The character $(\frac{\cdot}{F_1})$ is even and its conductor is
the product of the primes occurring to an odd power in $F_1$.
If $F_0$ is even, only the odd moduli occur. In both cases with
$l$ even below we have $b_i=b_i^*$ for every $i$.

If $l$ is odd, completing the square gives
$G_l(A,j)=e_l(-\overline{4A}j^2)G_l(A)$ for $(A,l)=1$.
By \eqref{gauss} (see also~\cite[Lemma 4.8]{Jones}),
\begin{equation}\label{Godd}
 \mathcal G_l(\mathbf j)=
 \left(\frac{F_0}{l}\right)S(m,h(\mathbf j)\overline{4F_0};l).
\end{equation}
Here $(\frac{F_0}{\cdot})$ is an even character modulo $4F_0$.

If $l=2v$ with $v$ odd, then $G_{2v}(A,j)=0$ for $A$ odd and
$j$ even, by translating by $v$. For odd $A,j$ we have
\begin{equation*}
 G_{2v}(A,j)=2G_v(\bar2 A,\bar2 j).
\end{equation*}
Thus all $j_i$ must be odd. Using $e_{2v}(ma)=(-1)^m e_v(\bar2 ma)$
for $a$ odd and substituting $a=2a'$ modulo $v$ gives
\begin{equation}\label{Gtwice}
 \mathcal G_{2v}(\mathbf j)=4(-1)^m
 \left(\frac{F_0}{v}\right)S(m,h(\mathbf j)\overline{16F_0};v).
\end{equation}

If $4\mid l$, translation by $l/2$ shows that all $j_i$ must be
even. Write $\mathbf j=2\mathbf z$ and $l=2^a v$ with $v$ odd.
For $(A,l)=1$ we have
\begin{equation*}
 G_l(A,2z)=e_l(-\bar A z^2)G_l(A),\qquad
 G_l(A)=G_{2^a}(Av)G_v(2^a A).
\end{equation*}
For any unit $b$ modulo $l$ the four factors at $2$ have product
$|G_{2^a}(b_1bv)|^4=4\cdot 2^{2a}$, since each $b_i/b_1$ is $1\bmod8$
and hence a square modulo $2^a$. Thus a change of variable makes the
first two factors equal and the last two their conjugates.
The four factors at $v$ have product $v^2(\frac{F_0}{v})$.
As $F_0\equiv1\pmod8$, quadratic reciprocity gives
$(\frac{F_0}{v})=(\frac{l}{F_0})$. Hence
\begin{equation}\label{Geven}
 \mathcal G_l(2\mathbf z)=4\chi_{F_0}(l) S(m,h(\mathbf z)\bar F_0;l),
 \qquad \chi_{F_0}(l)=\left(\frac{l}{F_0}\right).
\end{equation}

Lemma~\ref{spectral} requires a coprimality condition on the modulus.
To remove $4\mid l$ in \eqref{Geven}, extend the expression on the right and
its smooth weight to all $l$ coprime to $F_0$, then subtract the odd
moduli and the moduli $2v$ with $v$ odd. For odd $l$ use
$h\bar F_0\equiv 2h\overline{2F_0}\pmod l$. For $l=2v$ use
\begin{equation*}
 S(m,h\bar F_0;2v)=(-1)^{m+h} S(m,h\overline{4F_0};v).
\end{equation*}
Thus the moduli $l'$ and the parameters $(N,h')$ in
Lemma~\ref{spectral} are as follows. In the first two rows
$h=h(\mathbf j)$, and in the last three $h=h(\mathbf z)$.
\begin{equation*}
 \renewcommand{\arraystretch}{1.17}\begin{array}{lccc}
 \hline
 \text{Sum}&l'&N&h'\\ \hline
 \eqref{Godd}&l&4F_0&h\\
 \eqref{Gtwice}&v&16F_0&h\\
 \eqref{Geven}\text{ extended to }(l,F_0)=1&l&F_0&h\\
 \text{Subtraction for odd }l&l&2F_0&2h\\
 \text{Subtraction for }l=2v,\ v\text{ odd}&v&4F_0&h\\ \hline
 \end{array}
\end{equation*}
The last four rows are used only for odd $F_0$. In each row the
restriction on $l'$ is precisely $(l',N)=1$,
and the character is $(\frac{l'}{F_1})$ induced to modulus $N$.
The signs $(-1)^m$, $(-1)^{m+h}$ and the factor $\chi_{F_0}(2)$
are independent of $l'$ and can be absorbed into the weights.

\subsection{The size of the weights}
We now write $h$ for the second index $h'$ in each of these sums. By
\eqref{split} and \eqref{Jrange},
\begin{equation}\label{param}
 l'\asymp C\asymp D/d,\quad N\asymp A^4,\quad
 M=|m|\ll d^2 A^3,\quad |h|\ll P^{2\eta}J^2A^3.
\end{equation}
For fixed $\tau$ extract $1/l'$ from the summand, as required in
\eqref{spectralbound}. The prefactor $d/l^2$ in \eqref{poissonfour}
then contributes $O(d^2/D)$, the four integrals contribute
$O(P^4/U^2)$, and the Jacobian contributes $O(D^{-2})$.
By \eqref{deriv} the same bounds hold after any fixed number of
differentiations with respect to $l'/C$. Thus the weight and its
derivatives are bounded by a constant times
\begin{equation*}
 \frac{d^2}{D}\frac{P^4}{U^2}\frac1{D^2}.
\end{equation*}
After integration over $|\tau|\ll D^2U/X_K$ the resulting factor is
\begin{equation}\label{front}
 \frac{d^2}{D}\frac{P^4}{U^2}\frac{U}{X_K}
 =\frac{P^2d^2}{KY}.
\end{equation}

For $h=0$ we have $|S(m,0;l')|\le(m,l')$.
For $h\ne0$ we use Weil's bound~\cite[Corollary 11.12]{IK}.
Since $\sum_{l'\asymp C}(m,l')\ll C\tau(|m|)$, it follows that
\begin{equation*}
 \sum_{\substack{l'\asymp C\\(l',N)=1}}
 \frac{|S(m,h\bar N;l')|}{l'}
 \llp P^\e
 \begin{cases}1&h=0,\\ C^{1/2}&h\ne0.\end{cases}
\end{equation*}
If $D\le P^{33/50}$, the second bound costs at most
$O_\e(P^{33/100+\e})$. Counting the four shifts and four frequencies
trivially, we obtain for the contribution of $h=0$ or $D\le P^{33/50}$
\begin{align*}
 &\llp P^\e\sum_{d\le12K}\frac{P^2d^2}{KY}
                    A^4 J^4P^{33/100}\\
 &\llp P^{2+\e} K^3\frac{P^{33/100}}Y (1+Y/P)^4\\
 &\llp P^{2+\e} K^2\left(P^{-57/100}K+P^{-67/100}K^{5/2}\right)
 \llp P^{2+\e}K^2,
\end{align*}
where $P^{9/10}\ll Y\ll P\sqrt K$. In fact
$Y^{-1}(1+Y/P)^4\ll Y^{-1}+Y^3/P^4$, and
$-\tfrac{67}{100}+\tfrac52(0.2503)<0$.

\subsection{The number of representations of the dual index}
For larger moduli we must exploit the square norm in
\eqref{spectralbound}. For each $\mathbf r=(r_1,\ldots,r_4)$
and each row of the table, let $b_{\mathbf r}(h)$ count the tuples
$\mathbf j$ in \eqref{Jrange} giving the index $h$. We shall show that
\begin{equation}\label{multiplicity}
 \sum_{r_i\asymp A}\left(\sum_h b_{\mathbf r}(h)^2\right)^{1/2}
 \llp P^\e A^4J^2.
\end{equation}
Indeed, two tuples giving the same index satisfy
\begin{equation*}
 \sum_{i=1}^4\epsilon_i\frac{z_i^2-(z_i')^2}{r_i}=0,
 \qquad |z_i|,|z_i'|\le P^\eta J,
\end{equation*}
where we take $\mathbf z=\mathbf j$ in the first two rows.
Let $\mathcal I=\{i:z_i^2\ne(z_i')^2\}$ and $j=|\mathcal I|$.
For $i\notin\mathcal I$ there are $O(P^\eta AJ)$ choices for
$r_i,z_i,z_i'$. For $i\in\mathcal I$ fix $z_i,z_i'$ and write
$a_i=\epsilon_i(z_i^2-(z_i')^2)\ne0$. We use the elementary bound
\begin{equation*}
 \#\left\{(r_i)_{i\in\mathcal I}:r_i\asymp A,\
                 \sum_{i\in\mathcal I}\frac{a_i}{r_i}=0\right\}
 \llp P^{\e/2}A^{j/2}.
\end{equation*}
For $j\ge2$ let $d_i=r_i/(r_i,|a_i|)$ and let $F$ be their least
common multiple. For every prime dividing $F$ the largest power
occurring in the $d_i$ must occur at least twice, as is seen by
multiplying the reduced equation by $F$ and reducing modulo the prime.
Thus $F^2\mid\prod_i d_i$ and $F\ll A^{j/2}$. For fixed $F$, each
$d_i\mid F$ and $r_i/d_i\mid |a_i|$. All these integers are bounded
by fixed powers of $P$, so the divisor bound gives $O_\e(P^{\e/2})$
possibilities. The cases $j=0,1$ are immediate.
Consequently
\begin{align*}
 \sum_{r_i\asymp A}\sum_h b_{\mathbf r}(h)^2
 &\llp P^\e\sum_{j=0}^4 (AJ)^{4-j}J^{2j}A^{j/2}
 \llp P^\e A^4J^4,
\end{align*}
since each term differs from $A^4J^4$ by the factor
$(J/\sqrt A)^j\ll1$. Cauchy's inequality in $\mathbf r$ now gives
\eqref{multiplicity}.

\subsection{Application of Lemma~\ref{spectral}}
Suppose $D>P^{33/50}$ and split $h\ne0$ into dyadic intervals
$|h|\asymp B$. By \eqref{param} and \eqref{Jrange},
\begin{equation*}
 \frac{\sqrt{MB/N}}{C}\ll P^\eta\frac{dKJ}{D}
 \ll P^\eta\frac{K^2}{D}\ll1,\qquad
 \frac BN\ll P^{2\eta}\frac{J^2}A\ll P^{2\eta}.
\end{equation*}
Fix $\mathbf r$ and $\tau$, and group the weights by $h$. After
division by $d^2P^4/(D^3U^2)$, the derivative of order $j\ge0$
with respect to $l'/C$ is $\ll_j b_{\mathbf r}(h)$. We may therefore
apply Lemma~\ref{spectral} before integrating in $\tau$. Since
$\sqrt N\asymp A^2$ and $C^2M/N^2\ll D^2/A^5$, summation over the
dyadic ranges of $h$ using \eqref{front} and \eqref{multiplicity}
bounds the remaining contribution to \eqref{block} by
\begin{align*}
 &\llp P^\e\sum_{d\le12K}
 \frac{P^2d^2}{KY} A^6 J^2
 \left(1+\frac{d^2}A\right)^{1/2}
 \left(1+\frac{D^2}{A^5}\right)^\theta\\
 &\llp \frac{P^{2+\e}K^5}{Y}
 \left(1+\frac YP\right)^2
 \left(1+\frac{Y^2}{K^5}\right)^\theta.
\end{align*}
In the last step we used $A=K/d$, $D\le Y$ and
$\sum_d d^{-4+3/2+5\theta}\ll1$. After division by $P^{2+\e}K^2$
it remains to bound
\begin{equation*}
 K^3\left(\frac1Y+\frac{Y}{P^2}\right)
          \left(1+\frac{Y^2}{K^5}\right)^\theta.
\end{equation*}
Since $2\theta<1$, the term containing $1/Y$ decreases with $Y$
and the term containing $Y/P^2$ increases. At the respective
endpoints $P^{9/10}$ and $P\sqrt K$ we obtain
\begin{align*}
 P^{-9/10}K^3(1+P^{9/5}/K^5)^\theta&\ll P^{-0.089},\\
 P^{-1}K^{7/2}(1+P^2/K^4)^\theta&\ll P^{-0.014}.
\end{align*}
Indeed both expressions increase with $K$. For
$K\le5P^{\kappa}$, where $\kappa=1/4+3s\le0.2503$, the exponents
of $P$ are at most
\begin{equation*}
 -\tfrac9{10}+3\kappa+(\tfrac95-5\kappa)\theta,\qquad
 -1+\tfrac72\kappa+(2-4\kappa)\theta,
\end{equation*}
respectively, giving the stated bounds with $\theta=7/64$.
This proves \eqref{block} and hence Lemma~\ref{four}.

\section{The Kloosterman sum estimate}\label{spec}

The factor $\bar N$ in the second argument of
$S(m,h\bar N;l)$ suggests applying the Kuznetsov formula between
the cusps $\infty$ and $0$ of $\Gamma_0(N)$. The spectral large sieve
suffices for the regular spectrum. For the exceptional spectrum the
fact that $m$ is fixed allows us to use a longer range of moduli
in the estimate for its Fourier coefficient. This accounts for
the factor $(1+C^2M/N^2)^\theta$ in Lemma~\ref{spectral}.

We use the normalization of
Drappeau~\cite[(4.7)--(4.19)]{Dr} for $\Gamma_0(N)$ with character
$\chi$ and measure $\dd x\dd y/y^2$. The scaling matrices at
$\infty$ and $0$ are
\begin{equation*}
 \sigma_\infty=I,\qquad
 \sigma_0=\begin{pmatrix}0&-1/\sqrt N\\ \sqrt N&0\end{pmatrix}.
\end{equation*}
Both cusps are singular. For $\mathfrak a=\infty,0$ put
$\lambda_{f,\mathfrak a}(h)=\sqrt{|h|}\rho_{f,\mathfrak a}(h)$.
Thus for a Maa\ss{} form the nonconstant part at $\mathfrak a$ is
\begin{equation*}
 2\sqrt y\sum_{h\ne0}\lambda_{f,\mathfrak a}(h)
             K_{it_f}(2\pi|h|y)e(hx).
\end{equation*}
We use the same normalization for the Eisenstein series.
For a holomorphic cusp form of weight $k$ the expansion of
$y^{k/2}(f|_k\sigma_{\mathfrak a})(z)$ is
\begin{equation*}
 \sum_{h\ge1}\rho_{f,\mathfrak a}(h)(4\pi hy)^{k/2}e(hz),
 \qquad z=x+iy.
\end{equation*}
All bases are orthonormal. We denote the basis in weight $k$ by
$\mathcal B_k$. A sum over $t_f\in\R$ includes the
integral with measure $\dd t/(4\pi)$ over the continuous spectrum
at each singular cusp. For the exceptional eigenvalues write
$t_f=i\nu_f$. Since the forms are invariant under $\Gamma_1(N)$,
the bound of Kim and Sarnak~\cite[Appendix 2, p.~176]{KS} gives
$0<\nu_f\le\theta=7/64$. A constant eigenfunction has no nonzero
Fourier coefficients and is omitted.

\subsection{Mean squares of Fourier coefficients}
Let $(a_h)$ be supported on $|h|\asymp B$ of one sign, and put
\begin{equation*}
 A_f=\sum_h a_h\lambda_{f,\mathfrak a}(h),\qquad
 L_B=\max(1,N/B),\qquad L_m=\max(1,N^2/M^2).
\end{equation*}
For $V_0\ge1$ we shall use the spectral large sieve in the form
\begin{equation}\label{reg}
 \sum_{|t_f|\le V_0}\frac{|A_f|^2}{\cosh(\pi t_f)}
 +\sum_{\substack{2\le k\le V_0\\2\mid k}}\Gamma(k)
       \sum_{f\in\mathcal B_k}|A_f|^2
 \llp (V_0^2+B^{1+\e}/N)\|a\|_2^2.
\end{equation}
The first sum includes the exceptional spectrum. For negative
indices the holomorphic sum is omitted. We explain the normalization
and the dependence on the conductor. At $\infty$ we use
Drappeau~\cite[Proposition~4.7, (4.23)--(4.25)]{Dr}, with the
modification in the proof of Zacharias~\cite[Proposition~2.5]{Zach}.
The only loss in the conductor comes from the bound for twisted
Kloosterman sums in the proof of (4.20) of~\cite{Dr}. Here the
conductor is odd and squarefree. Hence Zacharias~\cite[Lemma~2.4]{Zach}
gives
\begin{equation}\label{twist}
 S_\chi(u,v;c)=\sstar_{a\bmod c}\chi(a)e_c(ua+v\bar a)
 \ll \tau(c)(u,v,c)^{1/2}c^{1/2}\qquad(N\mid c).
\end{equation}
Indeed on a block $B<h\le2B$ we have
\begin{equation*}
 \sum_{u,v\sim B}|a_u a_v|(u,v,c)^{1/2}
 \le\sum_{b\mid c}b^{1/2}
       \left(\sum_{\substack{h\sim B\\ b\mid h}}|a_h|\right)^2
 \le 2B\tau(c)\|a\|_2^2.
\end{equation*}
Thus the right side of (4.20) of~\cite{Dr} is
$\ll \tau(c)^{O(1)}c^{1/2}B\|a\|_2^2$ at $\infty$. The remaining
steps of that proof are unchanged and $\mu(\infty)=1/N$ in the
notation of~\cite{Dr}. For $N=1$ the conductor factor is already one.

We keep the holomorphic normalization of (4.23) of~\cite{Dr}.
If $f(z)=\sum_{h\ge1}c_f(h)h^{(k-1)/2}e(hz)$ at $\infty$, then
$\lambda_{f,\infty}(h)=(4\pi)^{-k/2}c_f(h)$. In terms of $c_f$
the weight in \eqref{reg} is therefore $\Gamma(k)/(4\pi)^k$.
A bounded number of blocks suffice for the range $|h|\asymp B$.

Reflection $z\mapsto-\bar z$ gives the estimate for negative
indices. Conjugation by $\sigma_0$ sends
$\left(\begin{smallmatrix}a&b\\Nc&d\end{smallmatrix}\right)$ to
$\left(\begin{smallmatrix}d&-c\\-Nb&a\end{smallmatrix}\right)$.
Since $\chi(a)=\overline{\chi(d)}=\chi(d)$, the Fricke involution is
unitary on the same space. It preserves the spectral decomposition
and identifies the Fourier coefficients at $0$ with those of the
transformed forms at $\infty$. Since the spectral sums are invariant
under unitary changes of basis, \eqref{reg} holds also at $0$,
including the integral over the continuous spectrum. Indeed, with
the scaling matrices transported by $\sigma_0$, reindexing the
Eisenstein series for $\Re s'>1$ permutes the singular cusps.
The identity continues to $\Re s'=1/2$, and changing cusp
representatives introduces at most factors of modulus one.

Let $\mathcal E$ denote the exceptional forms. We need
\begin{align}
 \sum_{f\in\mathcal E} L_B^{2\nu_f}|A_f|^2
 &\llp P^\e(1+B/N)\|a\|_2^2,\label{except}\\
 \sum_{f\in\mathcal E} L_m^{2\nu_f}|\lambda_{f,\infty}(m)|^2
 &\llp P^\e(1+M/N).\label{point}
\end{align}
For the single coefficient the ratio $N/M$ is squared in the
definition of $L_m$. To see where this extra power comes from, take $\mathfrak a=\infty$ and
restrict to $B<h\le2B$ as above.
Fix a nonnegative $V\in C_c^\infty((1,2))$, $V\not\equiv0$, and
let $\phi(x)=V(Yx)$, where $Y$ is sufficiently large and bounded
by a fixed power of $P$. Following Deshouillers and Iwaniec~\cite[\S8]{DI}
and Pascadi~\cite[Lemma~3.4]{Pas}, we use the lower bound
\begin{equation*}
 \widetilde\phi(i\nu)
 =\frac{2\pi}{\sin(\pi\nu)}
   \int_0^\infty (J_{-2\nu}(x)-J_{2\nu}(x))V(Yx)\frac{\dd x}x
 \gg Y^{2\nu}\qquad(0<\nu\le\theta).
\end{equation*}
For uniformity near $\nu=0$, put $t=\log(2/x)$ and
$A(v,x)=(x/2)^{2v}J_{-2v}(x)$. For $|v|\le\theta$ and small $x$ the
Bessel series gives $A(v,x)\ge c>0$ and $|\partial_v A(v,x)|\ll1$.
Consequently
\begin{equation*}
 e^{-2\nu t}(J_{-2\nu}(x)-J_{2\nu}(x))
 \ge c(1-e^{-4\nu t})-C\nu e^{-4\nu t}\gg\nu
\end{equation*}
for large $t$. Indeed, if $4\nu t\ge1$ then
$\nu e^{-4\nu t}\ll 1/t$ and the first term is bounded below.
If $4\nu t<1$, the first term is $\gg\nu t$.
This proves the asserted lower bound after division by $\sin(\pi\nu)$
and integration against $V(Yx)\dd x/x$.

Apply Kuznetsov's formula~\cite[Lemma 4.5, (4.13)]{Dr} at the pair
$\infty,\infty$, multiply by $\bar a_u a_v$ and sum over $u,v$.
On the spectral side the exceptional terms are nonnegative,
with $\cosh(\pi i\nu_f)=\cos(\pi\nu_f)\asymp1$.
By~\cite[Lemma 4.4, (4.12)]{Dr} and \eqref{reg}, the remaining
terms contribute
\begin{equation*}
 \llp (1+\log Y)\sum_{\substack{V_0\ge1\\ V_0\ \dyadic}}
 V_0^{-3}(V_0^2+B^{1+\e}/N)\|a\|_2^2
 \llp P^\e(1+B/N)\|a\|_2^2.
\end{equation*}
Consequently
\begin{align}
 \sum_{f\in\mathcal E}Y^{2\nu_f}|A_f|^2
 &\llp P^\e(1+B/N)\|a\|_2^2\notag\\
 &\quad+\left|\sum_{N\mid c}\frac1c
 \sum_{u,v\sim B}\bar a_u a_v S_\chi(u,v;c)
 V\left(\frac{4\pi Y\sqrt{uv}}c\right)\right|.\label{excK}
\end{align}
For \eqref{except} take $Y=N/(16\pi B)$. The support of $V$ would
require $c<8\pi YB<N$, so the sum over moduli is empty. Here and
below, if the chosen $Y$ is bounded, \eqref{reg} suffices.
This proves \eqref{except} on one positive block. Cauchy's inequality
over the bounded number of blocks, reflection and the Fricke
involution give the asserted form at both cusps.

For \eqref{point} we may assume $m=M>0$. Set $a_m=1$ and all other
coefficients equal to zero. Only a single Kloosterman sum remains
for each modulus, so we can increase $Y$ to $N^2/M^2$.
Now $c\asymp YM$, whence by \eqref{twist}
\begin{equation*}
 \sum_{\substack{N\mid c\\c\asymp YM}}\frac{|S_\chi(m,m;c)|}c
 \llp P^\e M^{1/2}\sum_{j\ll YM/N}(Nj)^{-1/2}
 \llp P^\e\frac{M\sqrt Y}N=P^\e.
\end{equation*}
Taking $B=M/2$ in \eqref{excK} proves \eqref{point}, since the
large sieve is valid for $B\ge1/2$.

\subsection{Proof of Lemma~\ref{spectral}}
We may assume $m>0$ by changing both signs, and we separate the
two signs of $h$. For the cusps $\infty,0$ we have
\begin{equation*}
 \begin{pmatrix}r&a\\-Nd&l\end{pmatrix}\sigma_0
 =\begin{pmatrix}a\sqrt N&-r/\sqrt N\\l\sqrt N&d\sqrt N\end{pmatrix},
 \qquad rl+Nad=1.
\end{equation*}
Thus the moduli are $l\sqrt N$ with $(l,N)=1$. Modulo left and
right translations, $a$ runs through the reduced classes modulo $l$
and $d\equiv\overline{Na}\pmod l$. Conversely each such pair of
classes gives a double coset, since $r=(1-Nad)/l$ is integral.
Its character factor is $\overline{\chi(l)}=\chi(l)$. Hence
\begin{equation}\label{cusp}
 S_{\infty0}(m,h;l\sqrt N)=\chi(l)S(m,h\bar N;l).
\end{equation}

We separate the weights in one Fourier expansion. Put
\begin{equation*}
 Z_0=\frac{\sqrt{MB/N}}C,\qquad
 \phi_h(x)=W_h\left(\frac{4\pi\sqrt{M|h|/N}}{Cx}\right).
\end{equation*}
By \eqref{cusp} the sum to be estimated is
\begin{equation*}
 \sqrt N\sum_{|h|\asymp B}
 \sum_{c\in\mathcal C(\infty,0)}
 \frac{S_{\infty0}(m,h;c)}{c}
 \phi_h\left(\frac{4\pi\sqrt{M|h|}}c\right),
\end{equation*}
where $\mathcal C(\infty,0)=\{l\sqrt N:l\ge1,\ (l,N)=1\}$.
The functions $\phi_h(Z_0u)$ are supported in a common compact
subinterval of $(0,\infty)$ and their derivatives of every fixed
order are $O_j(b_h)$. Expanding on a slightly larger interval of
length $R$ and inserting a fixed smooth cutoff $V$ equal to one
on the common support gives
\begin{equation*}
 \phi_h(x)=\sum_{j\in\Z} a_{h,j}\Phi_j(x),\qquad
 \Phi_j(x)=V(x/Z_0)e(jx/(RZ_0)),\qquad
 |a_{h,j}|\ll_A b_h(1+|j|)^{-A}.
\end{equation*}
We take the support of $V$ inside the larger interval.
Thus it suffices to treat coefficients $|a_h|\le b_h$ and a
single test function $\phi$ supported on $x\asymp Z_0$ with
$x^i\phi^{(i)}(x)\ll1$ for $0\le i\le4$. Indeed, dividing $\Phi_j$
by $(1+|j|)^4$ gives such a function, and $A=7$ suffices to sum
the resulting bounds.

Apply the Kuznetsov formula in~\cite[Lemma 4.5]{Dr}, using (4.13)
for $h>0$ and (4.14) for $h<0$. Since $Z_0\ll1$, the transforms
in~\cite[(4.9)--(4.11)]{Dr} satisfy
\begin{align*}
 |\dot\phi(k)|&\ll (1+|\log Z_0|)(1+k)^{-3},\\
 |\widetilde\phi(t)|+|\check\phi(t)|
 &\ll (1+|\log Z_0|)(1+|t|)^{-3}\qquad(t\in\R),\\
 |\widetilde\phi(i\nu)|+|\check\phi(i\nu)|
 &\ll (1+|\log Z_0|)Z_0^{-2\nu}\qquad(0<\nu\le\theta).
\end{align*}
For real $t$ and for $k$ this follows from~\cite[Lemma 4.4]{Dr}.
For $t=i\nu$ use the series for $J_{\pm2\nu}$ and $I_{\pm2\nu}$
\cite[(10.2.2), (10.25.2) and (10.27.4)]{DLMF} and
$|x^{2\nu}-x^{-2\nu}|\ll \nu|\log x|x^{-2\nu}$ for
$0<x\le1$. For $1\le x\ll1$ the derivatives in the order are
bounded on a compact set. Both estimates are uniform as $\nu\to0$.

For the regular spectrum, apply Cauchy's inequality on each dyadic
block of the spectral parameter and use \eqref{reg} at both cusps.
At $\infty$ we take the sequence supported at $m$ alone. The resulting
bound is
\begin{align*}
 &\ll \sqrt N(1+|\log Z_0|)\|b\|_2
 \sum_{\substack{V_0\ge1\\ V_0\ \dyadic}} V_0^{-3}
 (V_0^2+M^{1+\e}/N)^{1/2}(V_0^2+B^{1+\e}/N)^{1/2}\\
 &\llp P^\e\sqrt N(1+M/N)^{1/2}(1+B/N)^{1/2}\|b\|_2 .
\end{align*}
For the exceptional spectrum apply Cauchy's inequality in the form
\begin{align*}
 &\sum_{f\in\mathcal E} Z_0^{-2\nu_f}
              |\lambda_{f,\infty}(m)A_f|\\
 &\quad\le
 \max\left\{1,\left(\frac{Z_0^{-2}}{L_mL_B}\right)^\theta\right\}
 \left(\sum_{f\in\mathcal E}L_m^{2\nu_f}|\lambda_{f,\infty}(m)|^2\right)^{1/2}
 \left(\sum_{f\in\mathcal E}L_B^{2\nu_f}|A_f|^2\right)^{1/2},
\end{align*}
where $A_f$ is taken at the cusp $0$. By \eqref{point} and
\eqref{except} it remains to note that
\begin{equation*}
 \frac{Z_0^{-2}}{L_mL_B}\le
 \frac{C^2N}{MB}\cdot\frac{M^2}{N^2}\cdot\frac BN
 =\frac{C^2M}{N^2}.
\end{equation*}
Restoring the factor $\sqrt N(1+|\log Z_0|)$ and summing over the
Fourier modes proves
\eqref{spectralbound}. This completes the proof of Lemma~\ref{spectral}
and hence of Theorem~\ref{main}.

\section{Pairs of primes and binary quadratic forms}\label{rot:setup}
We turn to Theorem~\ref{thm:rot}. In the rest of the paper
$T=n^{1/3}$, $L=\log T$ and $Y=\lceil T\rceil$. We use $H$ for
the common index of the lattices and $Q$ for a quadratic form.
From the preceding sections we need only the two lemmas of
Section~\ref{common} and the divisor estimate \eqref{divisor}.

We now fix the sums of two pairs of primes. By \eqref{pairing}
the first four cubes in \eqref{comparable} contribute
\begin{equation}\label{rot:pairs}
 (a+x)^3+(a-x)^3+(b+y)^3+(b-y)^3
 =2(a^3+b^3)+6(ax^2+by^2).
\end{equation}
For fixed $a,b$ any isometry of $ax^2+by^2$ preserves this sum.
For sums of squares, Gaussian integers of equal norm give
isometries between sublattices of $\Z^2$. This construction
appears in Sun~\cite[(2.10)--(2.11)]{Sun} and in our work on prime
squares~\cite[\S2.3]{DLLSZ}. For cubes the quadratic form varies with
the centres, and the average involves four prime weights.

Set $a=uHA$ and $b=vHA$ in \eqref{rot:pairs}. For the construction
we want many pairs $(u,v)$ and a single squarefree $H$ for which
$ux^2+vy^2$ splits modulo each prime dividing $H$. To apply
Lemma~\ref{rot:progression} we also require each of these primes to
be $2\bmod3$. We first choose the parameters, then compare the
resulting lattices.

\subsection{The choice of parameters}
Set $w=\exp((\log Y)^{1/10})$, $W=\prod_{p\le w}p$ and $C_w=W/\varphi(W)$.
If a primitive character of conductor at most $w$ has a real zero
$\beta\ge1-1/(1000\log w)$ in $(0,1)$, denote that character by $\chi$
and its conductor by $q_0$. It is unique and real by the
Landau--Page theorem. Otherwise take $\chi=0$, $q_0=1$ and
$\beta=1$, as in Matthiesen, Ter\"av\"ainen and Wang~\cite[Definitions~4.3--4.4]{MTW}.

We need many pairs $(u,v)$ for the mean square over the centres.
In the final count we lose a factor $H^2$, so we must also
keep $H$ small. To meet both requirements we count coprime pairs
in all the intervals together before choosing one of them.

\begin{lemma}\label{rot:params}
There are $D=L^{1000+o(1)}$, a set $\rotU$ of $Z\ge D^{133/100}$ ordered
pairs $u,v\in[D,2D)$ with $uv$ squarefree and coprime to $42$, and a
squarefree $H$ coprime to $42nq_0$ such that
\begin{align*}
 k=\omega(H)=\lceil100\log D\rceil,\quad \log H\ll(\log L)^4,\\
 p\mid H\ \Longrightarrow\
 p>\exp((\log L)^2),\quad p\equiv2\bmod3,\quad
 \Big(\frac{-uv}{p}\Big)=1.
\end{align*}
For $A\equiv1\bmod126$ and $b\in\{7,9\}$ we have
\begin{equation}\label{rot:local}
 n-2(HA)^3(u^3+v^3)\in\{0,\pm2,\pm4\}\pmod b.
\end{equation}
\end{lemma}
\begin{proof}
Write
\begin{equation*}
 x=\log L,\qquad y=x^3,\qquad j=\lfloor 1000x/\log y\rfloor.
\end{equation*}
By the prime number theorem in fixed progressions there are
$b\asymp y/\log y$ primes in $[y,2y]$ congruent to $1\bmod126$.
Form the $N=\binom bj$ products of $j$ distinct such primes.
Cover their range by $s_0\ll j$ consecutive disjoint half-open
intervals of ratio $1.01$. If $N_i$ products lie in the $i$th
interval, the number of ordered pairs in a common interval is
\begin{equation*}
 \sum_{i=1}^{s_0}N_i^2\ge \frac{N^2}{s_0}\gg\frac{N^2}{j}.
\end{equation*}
Over the entire range at most
\begin{equation*}
 b\binom{b-1}{j-1}^{\!2}=\frac{j^2}{b}N^2=o(N^2/j)
\end{equation*}
pairs share a prime, since $j^3/b\ll(\log x)^{-2}$. Thus there
remain $\gg N^2/j$ coprime pairs whose entries lie in a common
interval. Some interval $[d,1.01d)$ therefore contains both
entries of $\gg N^2/j^2$ such pairs.

Fix a sufficiently large constant $m$ so that $[m,1.1m]$ contains
two primes in each reduced class modulo $126$, and put $D=md$.
Since $\log d=j\log y+O(j)$ and $\log(b/j)=2\log x+O(1)$, we have
\begin{equation*}
 \log D=1000x+o(x),\qquad
 \log N\ge j\log(b/j)\ge (2/3-o(1))\log D.
\end{equation*}

Prescribe $p\equiv1\bmod\ell$ for each odd prime $\ell\le2y$ other
than $3$, and $p\equiv2\bmod3$. For $2^a\asymp\exp(3x^2)$ prescribe
in turn all residues modulo $2^a$ in $(2^{a-1},2^a)$ congruent to
$1\bmod8$. Apply Linnik's theorem~\cite[Theorem~1.1]{Xyl} once
to each of the resulting reduced classes modulo
$2^a\prod_{3\le\ell\le2y,\,\ell\ {\rm prime}}\ell$.
The classes are distinct and the logarithm of the modulus is
$O(y+x^2)$. Thus we obtain $\gg2^a$ distinct primes
$p>2^{a-1}>\exp(x^2)$ with $\log p\ll y+x^2$. Discard the $O(L)$
primes dividing $42nq_0$ and multiply $k$ of those left to obtain $H$.
Since $k\ll x$, this gives
\begin{equation*}
 \log H\ll k(y+x^2)\ll x^4,\qquad
 4D<\min_{p\mid H}p\le H<w
\end{equation*}
for large $T$. Indeed $\log(4D)=O(x)$ and $\log w\asymp L^{1/10}$.

The unit cubes modulo $7$ and $9$ are $\pm1$. For either modulus
$\{0,\pm4\}+\{0,\pm2,\pm4\}$ covers every residue.
Both entries of the chosen pairs are $1\bmod126$. Since $H$ is
a unit modulo $126$, we can therefore choose two distinct primes
in $[m,1.1m]$ by the Chinese remainder theorem so that multiplying
the two entries by these primes gives \eqref{rot:local}. Use the
same two multipliers for all pairs. The multipliers are below $y$,
and the products lie in $[D,2D)$. The map is injective, so
\begin{equation*}
 Z\gg N^2/j^2\ge D^{4/3-o(1)}\ge D^{133/100}
\end{equation*}
for sufficiently large $T$, since $\log j=o(\log D)$ and
$4/3-133/100=1/300$. For $p\mid H$ we have $p\equiv1\bmod8$ and
$p\equiv1\bmod\ell$ for each prime $\ell\mid uv$. Quadratic
reciprocity gives the required symbol.
\end{proof}

\subsection{Equivalent lattices}
Fix $D,\rotU,H$ as in Lemma~\ref{rot:params} and put
\begin{equation*}
 U=T/(DH),\quad V=T^2/H,\quad X=UV,\quad T_0=DV,\quad
 I=[U/100,U/50].
\end{equation*}
Let $\rotA$ be the primes in $I$ congruent to $1\bmod126$, so
$|\rotA|\asymp U/L$. For $(u,v)\in\rotU$ write
$Q(x,y)=ux^2+vy^2$, $C=2(u^3+v^3)$ and
\begin{equation*}
 (\ell_1,\ell_2,\ell_3,\ell_4)=(uHA+x,uHA-x,vHA+y,vHA-y).
\end{equation*}
The roots $r\bmod H$ of $ur^2+v\equiv0\bmod H$ form a set $\rotR$
of size $M=2^k$, since there are two roots modulo each prime divisor
of $H$. On $\Gamma_r=\{(x,y)\in\Z^2:x\equiv ry\bmod H\}$,
$m=Q(x,y)/H$ is integral and
\begin{equation}\label{rot:identity}
 F(x,y)=\sum_i\ell_i^3=CH^3A^3+6HAQ(x,y)=H^2\mathcal T,\qquad
 \mathcal T=A(CHA^2+6m).
\end{equation}
Choose smooth $0\le\rho,\lambda\le1$ supported on $[10^{-7},10^{-6}]$
and $[1/500,1/10]$, with $\rho$ nonzero and $\lambda=1$ on $[0.009,0.041]$.
On the support of $\rho(m/T_0)$ one has $|x|,|y|\le T/1000$, whence
$0.009T\le\ell_i\le0.041T$ for $A\in I$.

We need both the number of classes and a uniform bound for the
number of points of a given value on one lattice.
\begin{lemma}\label{rot:lattices}
For fixed $u,v$ the lattices $\Gamma_r$ can be partitioned into $G\ll D\log(2D)$ classes
so that lattices in one class are carried onto one another by rational
isometries of $Q$ of determinant one. On each $\Gamma_r$ the number of
points of value $m>0$ is at most $12\tau(m)$.
\end{lemma}
\begin{proof}
Relative to the basis $B_r=\left(\begin{smallmatrix}H&r\\0&1\end{smallmatrix}\right)$,
where $0\le r<H$, the Gram matrix of $Q/H$ is
\begin{equation*}
 C_r=H^{-1}B_r^\top\operatorname{diag}(u,v)B_r
 =\begin{pmatrix}uH&ur\\ur&(ur^2+v)/H\end{pmatrix}.
\end{equation*}
It is integral and has determinant $\Delta=uv$. A shortest nonzero
vector for this form is primitive, so we can take it as the first
vector of a positively oriented basis of $\Z^2$. Adding a multiple
of this vector to the second gives a Gram matrix
$\left(\begin{smallmatrix}a&b\\b&c\end{smallmatrix}\right)$ with
$-a/2<b\le a/2$, $a\le c$ and $ac-b^2=\Delta$.
Thus $a\le 2\sqrt{\Delta/3}$. Write $J(m)$ for the number of roots of
$b^2\equiv-\Delta\bmod m$. Since $\Delta$ is odd and squarefree,
$J(m)\le2\cdot2^{\omega(m)}$ by the prime power bounds (at most four
at $2$, at most two elsewhere). If $P_r,P_{r'}\in\mathrm{SL}_2(\Z)$ give the same reduced
matrix, then
\begin{equation*}
 B_{r'}P_{r'}(B_rP_r)^{-1}\colon\Gamma_r\longrightarrow\Gamma_{r'}
\end{equation*}
is a rational isometry of $Q$ of determinant one. There are at most
$\sum_{a\le2\sqrt{\Delta/3}}J(a)\ll D\log(2D)$ possible reduced Gram matrices.

Now start with any primitive vector of value $m$ and reduce the
second basis vector so that $0\le b<m$. Since $a=m$, each admissible
$b$ determines $c$ and hence the Gram matrix. Two such bases giving
the same matrix differ by an orientation-preserving automorphism of
the lattice. There are at most six such automorphisms, since the image
of one shortest vector determines the automorphism and distinct
shortest vectors are separated by an angle of at least $\pi/3$.
Thus there are at most $6J(m)$ primitive vectors. Dividing out the
gcd of the coordinates in the basis $B_r$ gives the upper bound
\begin{equation*}
 6\sum_{g^2\mid m}J(m/g^2)
 \le12\sum_{g^2\mid m}2^{\omega(m/g^2)}=12\tau(m),
\end{equation*}
where the last identity follows on prime powers.
\end{proof}

For $m>0$ let $a_r(m)$ count all points of value $m$ with $|x|,|y|\le2Y$.
For each $y$ there are $O(T/H)$ choices of $x$. Hence
$\sum_{m>0}a_r(m)\ll V$. Also $m\ll T_0=DV$. By
Lemma~\ref{rot:lattices} and \eqref{divisor}, for each integer $2\le j\le9$,
\begin{equation}\label{rot:mom}
 \sum_{m>0} a_r(m)^j\ll DV L^{2^j}.
\end{equation}
The ninth moment serves two purposes. We use it to exclude the
primes in $\mathcal S$ at the end of the proof. Here interpolation
with the first moment gives
\begin{equation}\label{lattice:second}
 \sum_m a_r(m)^2
 \le\left(\sum_m a_r(m)\right)^{7/8}
     \left(\sum_m a_r(m)^9\right)^{1/8}
 \ll VD^{1/8}L^{64}.
\end{equation}
In Section~\ref{rot:arcs} the square root of this estimate enters
the error term. In particular the cost in $D$ from this step is
only $D^{1/16}$. As we shall see there, any lower bound
$Z\ge D^\zeta$ with fixed $\zeta>1307/1000$ suffices.

\section{Averaging the prime weights}\label{rot:replace}
The point of using isometries is that, for fixed $A,m$, the
four prime weights can be averaged without changing the sum of
the cubes. We shall estimate the mean square of the error in
this average.

On $[Y]=\{1,\ldots,Y\}$ put
$\Lambda_0(b)=C_w\id_{(b,W)=1}(1-\chi(b)b^{\beta-1})$ and set
\begin{equation*}
 g(b)=\lambda(b/T)\id_{\mathbb P}(b)\log b,\quad
 g_0(b)=\lambda(b/T)\Lambda_0(b).
\end{equation*}
Here $\mathbb P$ is the set of primes. Extend both functions by zero. All these weights are $O(L)$ by Mertens' theorem.
For a fixed pair $u,v$ and $a=g,g_0$ write
\begin{equation}\label{rot:Rg}
 R_a(t)=\rotE_{r\in\rotR}
 \sum_{\substack{A\in\rotA,\ (x,y)\in\Gamma_r\\m>0,\ \mathcal T=t}}
 \rho(m/T_0)\prod_{i=1}^4 a(\ell_i).
\end{equation}

The following bound is small enough to sum over all pairs of centres.
\begin{lemma}\label{rot:replacelemma}
Uniformly for $(u,v)\in\rotU$ we have
\begin{equation*}
 \sum_t |R_g(t)-R_{g_0}(t)|^2\ll XDL^{12}M^{-1/2}.
\end{equation*}
\end{lemma}
\begin{proof}
Fix a class $\rotB$ as in Lemma~\ref{rot:lattices} and a representative
$r_0\in\rotB$. For each $r\in\rotB$ choose a rational isometry of $Q$
of determinant one taking $\Gamma_{r_0}$ onto $\Gamma_r$, using the
identity for $r=r_0$. Denote the image of $(x_0,y_0)=(Hs+r_0j,j)$ by
$(x_r,y_r)$. Both coordinates are integral linear forms in $s,j$. Their
coefficients are $O(H)$, as is seen by comparing the values of $Q$ at
the two basis vectors and their images. In particular, $m$ and
$\mathcal T$ are independent of $r$. Write $\ell_{r,i}=\ell_i(A,x_r,y_r)$,
and put
\begin{equation*}
 d_r=\prod_i g(\ell_{r,i})-\prod_i g_0(\ell_{r,i}),\qquad
 d_{\rotB}=\rotE_{r\in\rotB}d_r.
\end{equation*}
We begin by estimating $d_{\rotB}$ on the box
\begin{equation*}
 \mathcal E=\{(A,s,j)\in\Z^3:A\in I,\ |s|,|j|\le10Y\}.
\end{equation*}
Here $A$ runs over all integers in $I$. We claim that
\begin{equation}\label{rot:box}
 \sum_{\mathcal E}|d_{\rotB}|^2\ll XL^8/|\rotB|.
\end{equation}
To estimate the diagonal terms, observe that $d_r\ne0$ implies
$|x_r|,|y_r|\le Y$, whence $|x_0|,|y_0|\le2Y$ by preservation of $Q$.
There are $O(Y)$ choices for $j$ and then $O(Y/H)$ choices for $s$.
Consequently $\sum_{\mathcal E}|d_r|^2\ll XL^8$.

For distinct $r,r'$ in this class the forms $x_r,y_r,x_{r'},y_{r'}$
are pairwise nonproportional. In coordinates $(\sqrt u\,x,\sqrt v\,y)$
the transition from one lattice to the other is a rotation.
If $x_r$ and $x_{r'}$ were proportional, this rotation would be
$\pm I_2$, forcing $\Gamma_r=\Gamma_{r'}$ and hence $r=r'$.
The same holds for $y_r,y_{r'}$. Proportionality of $x_r,y_{r'}$
or of $y_r,x_{r'}$ would force a quarter turn. In the original
coordinates such a map has an entry $\pm\sqrt{v/u}$, which is
irrational since $uv$ is squarefree and greater than one.

Take a prime $q\asymp Y(DH)^4$. The $2\times2$ determinants of the
coordinate forms in $s,j$ just considered are nonzero and
$O(H^2)<q$ in absolute value. Also $q\nmid2uvH$, and all
$\ell_{r,i}$ on the box lie among the centred representatives
modulo $q$.

For a finite abelian group let $\|a\|_{U^4}^{16}$ denote the average
of $\prod_{\nu\in\{0,1\}^4}\mathcal C^{|\nu|}a(b+\nu\cdot h)$ over the
base and four steps, with $\mathcal C$ complex conjugation. On $[Y]$
average over integer cubes all of whose vertices belong to $[Y]$.
At $w=\exp((\log Y)^{1/10})$ the estimate of Matthiesen,
Ter\"av\"ainen and Wang~\cite[Definitions~4.3--4.4 and Proposition~4.6, (4.5)]{MTW}
(see also Leng~\cite[Theorem~7]{Leng}) gives
\begin{equation*}
 \|\Lambda-\Lambda_0\|_{U^4[Y]}\ll\exp(-L^{\kappa_0}),
\end{equation*}
where $\Lambda$ is the von Mangoldt function and we may take any fixed
$0<\kappa_0<c_4/10$ in the notation of~\cite{MTW}. We deduce that
\begin{equation}\label{rot:gowers}
 \|g-g_0\|_{U^4(\rotF_q)}\ll\exp(-L^\kappa)
\end{equation}
for some $\kappa>0$. Indeed, each cube modulo $q$ with vertices in $[Y]$
lifts uniquely by lifting the base and each adjacent difference, since
$q>20Y$. Zero extension multiplies the sixteenth power of the norm by
the number of admissible integer cubes divided by $q^5$, at most one.
Removing higher prime powers costs $O(L(\sqrt Y\log Y/q)^{1/16})$ in
norm, by fixing one vertex. The normalized Fourier coefficients of
$\lambda(b/T)$ are $\ll(T/q)(1+T|a|/q)^{-2}$ at centred frequencies $a$,
by two summations by parts. Their absolute sum is bounded, and linear
phases preserve the norm.

For $r\ne r'$ expand $d_r$ by telescoping, and $d_{r'}$ as the
difference of its two products. In each resulting term one factor
is $g-g_0$. We use four applications of Cauchy's inequality to isolate
this factor. First expand the two interval indicators in $s,j$ by
Fourier inversion on $\rotF_q$, at a cost $O((\log q)^2)$ by the
geometric sum formula. Leave $\id_I(A)$ unexpanded.

Write $X_\pm=uHA\pm x_r$, $Y_\pm=vHA\pm y_r$ and use primes to
denote the forms corresponding to $r'$. Suppose the argument of
$g-g_0$ is $X_+$. Partition the other forms, including the argument
of the interval indicator, into four groups
\begin{equation*}
 \{X_-\},\qquad\{A,Y_+,Y_-\},\qquad
 \{X'_+,X'_-\},\qquad\{Y'_+,Y'_-\}.
\end{equation*}
The last three spans are generated by $A$ together with one of
$y_r,x_{r'},y_{r'}$, respectively. None contains $X_+$, by the
nonproportionality just proved. Nor is $X_+$ a multiple of $X_-$,
since $q\nmid 2uH$. The other choices of the distinguished form are
handled by interchanging signs or the roles of the two coordinates.

For each $i$ choose $v_i\in\rotF_q^3$ annihilating every form in
group $i$ and satisfying $X_+(v_i)=1$. Divide the seven other weight
factors by their supremum bounds. Write $z=(A,s,j)$, let $B$ be the
factor in the first group and $G$ the product of the remaining factors,
including the Fourier phase. Since $B(z+tv_1)=B(z)$,
\begin{equation*}
 |\rotE_z B(z)G(z)|^2
 \le \rotE_z|\rotE_t G(z+tv_1)|^2
 =\rotE_{z,h}G(z+hv_1)\overline{G(z)}.
\end{equation*}
All translated copies of the next group remain invariant in its assigned
direction. Iterating introduces four independent target steps, and the
phase disappears after two differences. The target form maps the uniform base point
onto the uniform measure on $\rotF_q$. Taking the sixteenth root
therefore bounds the normalized average by the norm in \eqref{rot:gowers}. Restoring the seven bounds, the Fourier coefficients and the factor
$q^3$ for the unnormalized sum gives
\begin{equation*}
 \left|\sum_{\mathcal E}d_rd_{r'}\right|\ll q^3L^{10}\exp(-L^\kappa)
 =o(X/M),
\end{equation*}
since $q^3M/X\ll D^{13}H^{14}M$ and $\log(DH)\ll(\log L)^4$.
Together with the diagonal estimate this proves \eqref{rot:box}.

We now restrict to $A\in\rotA$ and $\rho(m/T_0)\ne0$, denoting
these restrictions by a prime on sums. They imply $(A,s,j)\in\mathcal E$,
so \eqref{rot:box} still bounds the sum of squares over this smaller set. For $0<t\ll T^3$
at most three primes $A\in\rotA$ can divide $t$, since $A>T^{9/10}$.
Each fixes $m=(t/A-CHA^2)/6$. Under the isometries the radial weight
is unchanged, so the normalized contribution of this class is
\begin{equation*}
 E_{\rotB}(t)=
 \sum_{\substack{A\in\rotA,\,(x_0,y_0)\in\Gamma_{r_0}\\m>0,\ \mathcal T=t}}
 \rho(m/T_0)\,d_{\rotB}(A,s,j).
\end{equation*}
In particular $R_g-R_{g_0}=\sum_{\rotB}(|\rotB|/M)E_{\rotB}$.
Cauchy's inequality gives
\begin{align*}
 \sum_t|E_{\rotB}(t)|^2
 &\ll\sum_{A,s,j}'a_{r_0}(m)|d_{\rotB}|^2\\
 &\le\Big(|\rotA|\sum_m a_{r_0}(m)^3\Big)^{1/2}
 \Big(\sum_{A,s,j}'|d_{\rotB}|^4\Big)^{1/2}
 \ll (XD L^7)^{1/2}(XL^{16}/|\rotB|)^{1/2}
\end{align*}
by \eqref{rot:mom}, \eqref{rot:box} and $|d_{\rotB}|\ll L^4$.
By convexity and Cauchy's inequality,
\begin{equation*}
 \sum_t |R_g(t)-R_{g_0}(t)|^2
 \ll XD^{1/2}L^{23/2}\frac{\sum_{\rotB}\sqrt{|\rotB|}}{M}
 \le XD^{1/2}L^{23/2}\sqrt{G/M}.
\end{equation*}
Since $G\ll D\log(2D)$, this proves the lemma.
\end{proof}

\subsection{Why the fourth uniformity norm occurs}
The identity of the two sums of cubes prevents a corresponding
$U^3$ estimate for general bounded weights. To see this, take distinct
$r,r'$ in one class, as we may since $M/G\to\infty$. For each
$c\in\rotF_q^\times$ we have
\begin{equation*}
 \|e(cb^3/q)\|_{U^3(\rotF_q)}^8
 =\rotE_{h_1,h_2,h_3}e(-6ch_1h_2h_3/q)=2/q-1/q^2.
\end{equation*}
On centred representatives put $\lambda_T(b)=\lambda(b/T)$ and define
\begin{equation*}
 f_*(b)=\tfrac12\lambda_T(b),\qquad
 f_c(b)=f_*(b)(1+\cos(2\pi cb^3/q)).
\end{equation*}
Both functions take values in $[0,1]$ and the Fourier bound above yields
$\|f_c-f_*\|_{U^3}\ll q^{-1/8}$. Define $d_{r,c}$ as $d_r$ with
$(g,g_0)$ replaced by $(f_c,f_*)$, and put $W_r=\prod_i\lambda_T(\ell_{r,i})$.
Expansion gives $d_{r,c}$ as $W_r$ times a sum of phases with nonnegative
coefficients of total mass at most one. The two terms obtained by choosing all positive or all negative
frequencies have coefficient $4^{-4}$ each. Since
$\sum_i\ell_{r,i}^3=\sum_i\ell_{r',i}^3$, two opposite choices give
constant phases in the product. Every other phase has mean at least
$-1/(q-1)$ over $c\ne0$. Hence
\begin{equation*}
 \rotE_{c\ne0} d_{r,c}d_{r',c}\ge
 W_rW_{r'}\big(2\cdot4^{-8}-1/(q-1)\big).
\end{equation*}
For $|x_0|,|y_0|\le T/2000$ all the cutoffs are one by preservation of
$Q$. This accounts for $\gg X$ points of $\mathcal E$. For some $c$ the
sum of the product over the box is thus $\gg X$, whereas
$q^3\|f_c-f_*\|_{U^3}\ll q^{23/8}=o(X/M)$. Thus a direct estimate of this kind in terms of $U^3$ fails
even for nonnegative weights.

\section{The counting integral and the minor arcs}\label{rot:arcs}
Put $P_0=2T/5$ and define
\begin{equation*}
 f(\alpha)=\sum_{P_0\le p<2P_0}e(\alpha p^3),\qquad
 R(m)=\int_{\T}f(\alpha)^4e(-m\alpha)\dd\alpha,
\end{equation*}
where $p$ runs over primes. Since $H^2\le P_0^{1/20}$ and $H<P_0$,
Lemma~\ref{rot:progression} with both lengths equal to $P_0$ and $h=H^2$ gives
\begin{equation}\label{rot:coeff}
 \sum_t R(n-H^2t)^2\ll T^5 L^{100}/H^2 .
\end{equation}
With the weights of \eqref{rot:Rg} on the first four bases, we seek
a lower bound $\mathcal N\gg\rotX$, where
\begin{equation}\label{rot:weighted}
 \mathcal N=\sum_{(u,v)\in\rotU}\sum_t R_g(t)R(n-H^2t),\qquad
 \rotX=ZUVT L^{-5}=\frac{ZT^4}{DH^2L^5}.
\end{equation}
By Cauchy's inequality, Lemma~\ref{rot:replacelemma} and
\eqref{rot:coeff},
\begin{align*}
 \left|\mathcal N-\sum_{(u,v)\in\rotU}\sum_t R_{g_0}(t)R(n-H^2t)\right|
 &\ll Z(XD)^{1/2}L^6 M^{-1/4}T^{5/2}L^{50}/H\\
 &=\rotX DL^{61}M^{-1/4}=o(\rotX),
\end{align*}
since $M\ge D^{100\log2}$.

The common factor $H^2 A$ in \eqref{rot:identity} suggests taking
the major arcs in a dilated variable. For each integer $A\in I$ write
\begin{align*}
 b_{A,u,v,r}(\theta)&=\sum_{(x,y)\in\Gamma_r}
 \rho(m/T_0)\prod_{i=1}^4g_0(\ell_i)\,e(6m\theta),\\
 T_A(\theta)&=\sum_{(u,v)\in\rotU}e(CHA^2\theta)
 \rotE_{r\in\rotR} b_{A,u,v,r}(\theta),\qquad K_A=H^2A .
\end{align*}
By \eqref{rot:identity} and orthogonality,
\begin{equation}\label{rot:circle}
 \mathcal N=\sum_{A\in\rotA}\int_{\T}T_A(K_A\alpha)
 f(\alpha)^4e(-n\alpha)\dd\alpha+o(\rotX).
\end{equation}
In the variable $\theta=K_A\alpha$ take $\rotM$ to be the union of the
arcs of radius $Q_2/T_0$ about reduced fractions $a/q$ with
$q\le Q_2=\exp(L^{3/10})$, and put $\rotm=\T\setminus\rotM$.
They are disjoint since $2Q_2^3<T_0$. We have $D,H=Q_2^{o(1)}$.
The coefficient $K_A$ makes the variable $\theta$ convenient
for a mean square but leaves $f$ in the original variable.
We shall estimate the second moment of $T_A$ in $\theta$ on
$\rotm$. For the major arcs we shall pass back to $\alpha$ before
approximating $f$.

\subsection{Truncating the sieve}
On the minor arcs we need a small modulus for the progressions
in $A$. On the major arcs we can afford a longer sum of divisors,
but we must compensate for the number of arcs. We give one truncation estimate
with two choices of the cutoff.

Fix $r\in\rotR$ and take its representative in $[0,H)$. For $z=(s,j)$ write $x=Hs+rj$, $y=j$, and put
\begin{equation*}
 B_z=\prod_i\ell_i,\qquad a(z)=\omega((B_z,W)),\qquad
 \mathcal P=\{z\in\Z^2:|x|,|y|\le2Y\}.
\end{equation*}
On the support of $\rho(m/T_0)$ we have $\lambda(\ell_i/T)=1$,
so the product of the four model weights is
\begin{equation*}
 C_w^4\id_{a(z)=0}\prod_i(1-\chi(\ell_i)\ell_i^{\beta-1}).
\end{equation*}
For $K=\lfloor L^\nu\rfloor$, $\nu=1/20$ or $2/5$, replace the indicator by
$S_K(z)=\sum_{d\mid (W,B_z),\,\omega(d)\le K}\mu(d)$. The absolute
error is at most $\binom{a(z)}K$ by the alternating binomial identity.
Uniformly for integer $A\in I$ we have
\begin{equation}\label{rot:sieve}
 V^{-1}\sum_{z\in\mathcal P}\binom{a(z)}K^4+
 \rotE_{z\bmod W}\binom{a(z)}K^4\ll \exp(-cK\log K).
\end{equation}
Indeed the density of $p\mid B_z$ is at most $4/p$ for $p\nmid H$
by invertibility of the coordinate change, and $1/p$ for $p\mid H$
where the condition is $p\mid j$. The union of four sets of $K$
primes has size $K\le i\le4K$, with at most $15^i$ assignments.
The product $d$ of the primes in the union satisfies
$d\le w^{4K}=T^{o(1)}$. Counting $j$ and then $s$ shows that each
class of $z\bmod d$ contains $O(V/d^2)$ points of $\mathcal P$.
The Chinese remainder theorem now bounds the left side of
\eqref{rot:sieve} by a constant times
\begin{equation*}
 \sum_{i=K}^{4K}\frac1{i!}
 \left(60\sum_{p\le w}\frac1p\right)^i.
\end{equation*}
This gives \eqref{rot:sieve} since $\sum_{p\le w}p^{-1}\ll\log L$.

\subsection{Cancellation over the centres}
The point of varying both $u$ and $v$ is that the phases
$e(CHA^2\theta)$ separate most pairs of centres. We shall prove
\begin{equation}\label{rot:minor}
 \sum_{A\in\rotA}\int_{\rotm}|T_A(\theta)|^2\dd\theta
 \ll UZV D^{1/8+o(1)}L^{72}.
\end{equation}
Since the integrals are nonnegative, we can extend the sum to all
integers $A\in I$ before expanding the square. Write $b_A=b_{A,u,v,r}$
and use primes to distinguish the second set of indices. By Parseval and
\eqref{lattice:second}, $\int_{\T}|b_A|^2\ll VD^{1/8}L^{72}$.
Each value of $C$ has at most $2\tau(C/2)=D^{o(1)}$ pairs, since $u+v$ divides
$C/2$ and fixes $uv$. Cauchy's inequality therefore gives the required
bound for $C=C'$.

For $D_0=C-C'\ne0$ and fixed directions we must estimate
\begin{equation*}
 \sum_{A\in I\cap\Z}\int_{\rotm}e(D_0HA^2\theta)b_A(\theta)
 \overline{b'_A(\theta)}\dd\theta.
\end{equation*}
In both factors truncate the sieve with $\nu=1/20$. For each truncation
error $E_A$, Cauchy's inequality at each frequency gives
\begin{equation*}
 \int_{\T}|E_A|^2
 \ll L^8\Big(\sum_{m>0}a_r(m)^3\Big)^{1/2}
 \Big(\sum_{z\in\mathcal P}\binom{a(z)}K^4\Big)^{1/2}
 \ll_J VL^{-J}
\end{equation*}
for every fixed $J$, by \eqref{rot:mom} and \eqref{rot:sieve}. Thus all
errors are negligible even after summing over $Z^2\ll D^4$ pairs.

For each pair of retained divisors $d,d'\le w^K$, split $A$ into
classes $a_0$ modulo $h_0=dd'q_0\le\exp(O(L^{3/20}))$. This fixes all divisibility tests and
character values for each $z$. Omitting $C_w^4\mu(d)$, interpolate
the first factor to real $a\in I$ by
\begin{equation*}
 B(a,\theta)=\sum_{(x,y)\in\Gamma_r}\rho(m/T_0)\id_{d\mid B_z(a_0)}
 \prod_i\big(1-\chi(\ell_i(a_0))\ell_i(a)^{\beta-1}\big)e(6m\theta).
\end{equation*}
Only points on the support are used. There $\ell_i(a)\asymp T$ and
$|\partial_a\ell_i|\ll T/U$. Parseval and \eqref{lattice:second} give
$\int_{\T}(|B|^2+U^2|\partial_aB|^2)\ll VD^{1/8}L^{64}$,
also for the second factor $B'$.

For $\theta\in\rotm$ and every subinterval $I'\subset I$ we have
\begin{equation}\label{rot:weyl}
 \left|\sum_{\substack{A\in I'\cap\Z\\ A\equiv a_0\bmod h_0}}
 e(D_0HA^2\theta)\right|\ll (U/h_0)Q_2^{-1/10}.
\end{equation}
Indeed put $Y_1=U/h_0$, $B_0=Q_2^{1/4}$ and $\zeta=D_0Hh_0^2\theta$.
Choose coprime $b,l$ with $1\le l\le Y_1^2/B_0$,
$|l\zeta-b|\le2B_0/Y_1^2$ by Dirichlet approximation. If $l\le B_0$,
then $\theta$ is within $2B_0/(|D_0|HU^2)=2B_0D^3/(|D_0|T_0)<Q_2/T_0$
of a fraction of denominator at most $B_0|D_0|Hh_0^2<Q_2$, a contradiction.
On squaring the sum in \eqref{rot:weyl} and summing geometric
progressions, we obtain the upper bound
\begin{equation*}
 O\left(Y_1+\sum_{1\le j\le Y_1}\min(Y_1,\|2j\zeta\|^{-1})\right)
 \ll (Y_1^2/l+Y_1+l)\log(2lY_1).
\end{equation*}
In blocks
of length $\lfloor l/16\rfloor$ the points are separated by $1/(2l)$,
since $|\zeta-b/l|\le2/l^2$. Taking square roots gives
$O(Y_1 Q_2^{-1/8}\sqrt L)$, proving \eqref{rot:weyl}.

Apply partial summation on the progression $A\equiv a_0\bmod h_0$.
By the mean square bounds for $B,B'$ and their derivatives,
\begin{equation*}
 \int_{\rotm}\left(
 |B(a_1,\theta)\overline{B'(a_1,\theta)}|
 +\int_I|\partial_a(B(a,\theta)\overline{B'(a,\theta)})|\dd a
 \right)\dd\theta\ll VD^{1/8}L^{64},
\end{equation*}
where $a_1$ is the right endpoint of $I$. Combining this with
\eqref{rot:weyl} and summing over the $h_0$ progressions, we obtain
a bound of $O(UVD^{1/8}L^{64}Q_2^{-1/10})$ for each pair of divisors
and directions. The directions carry normalized weights. The
remaining factors, namely $C_w^8$, $Z^2$ and the number of divisor
pairs, have product at most $\exp(O(L^{3/20}))$. Since
$Q_2=\exp(L^{3/10})$, the contribution from $C\ne C'$ is
$O_J(UVL^{-J})$ for every fixed $J$. This proves \eqref{rot:minor}.

\subsection{The coefficient of the fixed integer}
In returning to the original variable $\alpha$ we again exploit the
fact that a nonzero integer of size $O(T^3)$ has few divisors in
$\rotA$. Put $c_A(j)=\int_{\rotm} T_A(\theta)e(-j\theta)\dd\theta$.
For a frequency $m$ of $f^4$, setting $\alpha=(b+\theta)/K_A$
gives the factor $K_A^{-1}\sum_{b\bmod K_A}e((m-n)b/K_A)
=\id_{K_A\mid n-m}$. With $t=(n-m)/H^2$ the minor arc term of
\eqref{rot:circle} is therefore
\begin{equation*}
 \sum_{|t|\le5T^3/H^2}R(n-H^2t)\sum_{\substack{A\in\rotA\\ A\mid t}}c_A(t/A).
\end{equation*}
For $t\ne0$ the inner sum has at most three terms. Its squared modulus
summed over these $t$ is $\ll\sum_{A\in\rotA}\sum_j|c_A(j)|^2$.
By Parseval, \eqref{rot:coeff} and \eqref{rot:minor}, the nonzero terms
divided by $\rotX$ contribute
\begin{equation*}
 \ll \frac{T^{5/2}L^{50}}{H\rotX}
 (UZV D^{1/8+o(1)}L^{72})^{1/2}
 = L^{91}D^{9/16+o(1)}Z^{-1/2}.
\end{equation*}
Here $UV=T^3/(DH^2)$. By Lemma~\ref{rot:params} the exponent of
$L$ in the last bound is at most
\begin{equation*}
 91+1000\left(\frac9{16}-\frac{133}{200}\right)+o(1)
 =-\frac{23}{2}+o(1).
\end{equation*}
For $t=0$ the divisor bound is unavailable. Since $T_A$ has only positive frequencies, $|c_A(0)|=|\int_{\rotM}T_A|
\ll ZVL^4 Q_2^3/T_0=T^{o(1)}$. Fixing two primes and factoring the
remaining sum of cubes gives $R(n)\ll T^{2+o(1)}$. The zero term is
$O(T^{3+o(1)})=o(\rotX)$.

\section{The major arcs and the proof of Theorem~\ref{thm:rot}}\label{major}

\subsection{Lifting the arcs}
An arc about $a/q$ in the variable $\theta$ lifts under
$\theta=K_A\alpha$ to the intervals
\begin{equation*}
 \alpha=(a/q+b)/K_A+\delta,\qquad b\bmod K_A,\qquad
 |\delta|\le Q_2/(K_AT_0)\le100Q_2/T^3 .
\end{equation*}
Reduce each centre to $c/d$. We have $d\le qK_A\le T^{1+o(1)}$
and $d|\delta|\le T^{-2+o(1)}$. In particular
$d\le P_0^{12/7}$ and $d|\delta|<P_0^{-12/7}$. Thus Kumchev's
estimate~\cite[Theorem~3, (1.12)]{Kum06} with $k=3$ and
$\e_0=1/100$ gives, for some absolute $c_1\ge1$,
\begin{equation}\label{rot:kum}
 |f(c/d+\delta)|\ll T^{13/14+\e_0}
    + T L^{c_1} d^{-1/2+\e_0}(1+T^3|\delta|)^{-1/2}.
\end{equation}

If $A\mid d$, then $d\ge A=T^{1+o(1)}$, and
$|f(c/d+\delta)|\ll T^{13/14+\e_0}$. For fixed $a/q,\delta$,
orthogonality bounds the sum of $|f|^2$ over all $b$ by $K_A$
times the number of pairs of primes in the interval with equal cubes
modulo $A$. Since $A$ is prime, each first prime allows at most three
residue classes for the second. The sum is therefore
$O(K_AT(1+T/A))=T^{2+o(1)}$. Consequently the sum of $|f|^4$ over
the $b$ with $A\mid d$ is $\ll T^{27/7+2\e_0+o(1)}$.
Since $\|T_A\|_\infty\ll ZVL^4$, their total contribution to
\eqref{rot:circle} is
\begin{equation*}
 \ll|\rotA|ZVL^4 Q_2^3 T^{-3}T^{27/7+2\e_0+o(1)}=o(\rotX)
\end{equation*}
since $27/7+2\e_0<4$.

If $A\nmid d$, multiplying $c/d$ by $K_A$ gives denominator
$d/(d,H^2)$. Conversely $d/(d,H^2)\le Q_2$ forces $d\le H^2Q_2<A$.
Thus the remaining arcs are precisely
\begin{equation}\label{rot:lift}
 \alpha=c/d+\delta,\quad (c,d)=1,\quad d/(d,H^2)\le Q_2,
 \qquad |\delta|\le Q_2/(K_AT_0),
\end{equation}
each occurring once. Put $\xi=T^3\delta$. Since
$d,1+|\xi|\le T^{o(1)}$, the first term on the right of
\eqref{rot:kum} is absorbed by the second. Hence
\begin{equation}\label{rot:prime}
 |f(\alpha)|\ll T L^{c_1}d^{-1/2+\e_0}(1+|\xi|)^{-1/2}.
\end{equation}

\subsection{The lattice sum on these arcs}
Fix $A\in\rotA$, $(u,v)\in\rotU$ and $r\in\rotR$. The corresponding sum
in $T_A(K_A\alpha)$ is
$G_r(\alpha)=\sum_{\Gamma_r}\rho(m/T_0)(\prod_i g_0(\ell_i))e(\alpha F)$.
Expanding the four factors $1-\chi(\ell_i)\ell_i^{\beta-1}$ gives
one term for each subset $S$ of $\{1,2,3,4\}$. With brackets denoting
the least common multiple, put
\begin{align*}
 D_S(c,d)&=C_w^4\rotE_{z\bmod[W,q_0,d]}
  \id_{(B_z,W)=1}\Big(\prod_{i\in S}\chi(\ell_i)\Big)e(cF/d),\\
 I_S(\xi)&=\int_{\mathbb R^2}\rho(Q(t)/D)
  \Big(\prod_{i\in S}\ell_i(Tt)^{\beta-1}\Big)e(\xi F(Tt)/T^3)\dd t .
\end{align*}
The arguments $Tt$ denote $(x,y)$ and the integrand is extended by zero
off the support of $\rho(Q(t)/D)$. In particular $I_S\ll1$. Uniformly
on \eqref{rot:lift} we have, for some $c_2>0$,
\begin{equation}\label{rot:gr}
 G_r(c/d+\delta)= V\sum_S(-1)^{|S|}D_S(c,d)I_S(\xi)
    +O(V\exp(-c_2 L^{2/5})).
\end{equation}
Apply \eqref{rot:sieve} with $\nu=2/5$ to both $G_r/V$ and $D_S$.
H\"older's inequality bounds the cost of the two truncations by $O(L^4\exp(-c'K\log K))$. For a retained divisor
$d'$ split $z$ into classes modulo $l=[d',q_0,d]\le\exp(O(L^{1/2}))$.
All residue factors are then constant. In the scaled $(x/T,y/T)$ plane
a fundamental cell has area $l^2/V$ and diameter $O(lH/T)$. The real
integrand has uniformly bounded support and first derivatives
$O(1+|\xi|)$. Comparing each cell average with its lattice value costs
$O((V/l^2)(1+|\xi|)lH/T)$ per class. Summing over $l^2$ classes and
$\le w^K$ divisors costs $VT^{-1+o(1)}$ including the sieve normalization.
As $l\mid[W,q_0,d]$, the residue averages agree with the truncated $D_S$.
Restoring the full sieve gives \eqref{rot:gr}.

For $(d,A)=1$, write $d=d_0d_1$ with $d_0$ supported on primes dividing
$6H$ and $(d_1,6H)=1$. We claim
\begin{equation}\label{rot:ds}
 \frac1d\sstar_{c\bmod d}|D_S(c,d)|
 \le C_w^4\tau(d_1)^{1/2}d_1^{-1/2}.
\end{equation}
By the Chinese remainder theorem, after removing $C_w^4$ the factors
separate over primes. At $p^a\parallel d_1$, the change to $x,y$ is
invertible modulo $p^a$. The weights separate in $x,y$ and one of
$6HAu,6HAv$, say $\gamma$, is a unit. Bound the other coordinate by one
and average any weight of longer period over lifts modulo $p^a$. The
resulting weight $b(t)$ has modulus at most one. Cauchy's inequality gives
\begin{equation*}
 p^{-a}\sstar_{c\bmod p^a}
 \big|\rotE_{t\bmod p^a} b(t)e(c\gamma t^2/p^a)\big|
 \le\big(p^{-2a}\#\{t,t'\bmod p^a:t^2\equiv(t')^2\bmod p^a\}\big)^{1/2}.
\end{equation*}
This is at most $((a+1)p^{-a})^{1/2}$, since, for each $0\le i\le a$, the conditions
$p^i\mid t-t'$ and $p^{a-i}\mid t+t'$ admit $p^a$ pairs
modulo $p^a$ by invertibility of $2$. The reduced numerators vary independently up to unit
multipliers. All other factors have modulus at most one.

Take $Q_1=L^{J_0}$ with fixed $J_0>100(4c_1+20)$. In integrating
$G_r f^4 e(-n\alpha)$ on \eqref{rot:lift}, the error in \eqref{rot:gr}
costs $\ll VT(H^2 Q_2)^2 Q_2\exp(-c_2 L^{2/5})$. For the other terms
\eqref{rot:prime} and \eqref{rot:ds} give at denominator $d$ the bound
\begin{equation*}
 \ll VT L^{4c_1+4}\frac{\tau(d_1)^{1/2}}{d^{1-4\e_0}d_1^{1/2}}
                    \frac{\dd\xi}{(1+|\xi|)^2}.
\end{equation*}
The arithmetic factor is summable uniformly even with a factor $d^{1/8}$.
Indeed $3/2-4\e_0-1/8>1$ and
$\prod_{p\mid6H}(1-p^{-1+4\e_0+1/8})^{-1}\ll1$ by
Lemma~\ref{rot:params}. Restricting to $d,|\xi|\le Q_1$ therefore costs
$o(VT/L^4)$. All these smaller arcs lie in \eqref{rot:lift}, since
$T^3/(K_AT_0)=U/A\in[50,100]$ and $Q_1<Q_2$ for large $T$.

For $d\le Q_1$ and $S\ne\varnothing$, $D_S(c,d)\ll_J L^{-J}$ for every
fixed $J$. This is immediate if $\chi=0$. Otherwise
$1-\beta\ll L^{-1/10}$, whereas $1-\beta\gg_\eta q_0^{-\eta}$
by Siegel's theorem~\cite[Theorem~5.28]{IK}. Hence $q_0>L^b$ eventually
for every fixed $b>0$ by taking $\eta<1/(10b)$. The odd part of the
conductor is squarefree and its $2$-part is at most $8$.
Since $(q_0,H)=1$ and $A>w\ge q_0$, we have
$q_1=\prod_{p\mid q_0,\,p\nmid6HAuvd}p\ge q_0/(24uvd)$.
At each $p\mid q_1$ choose a pair meeting $S$, with unit centre $a$.
The additive phase is constant at $p$. With one selected form the linear
Legendre sum vanishes before deleting $t=\pm a$, which costs at most one.
With two selected forms the sum of $(\frac{a^2-t^2}{p})$ is
$-(\frac{-1}{p})$, and both excluded terms vanish. This follows by counting
$(t-h)(t+h)=a^2$. The normalized bound at $p$ is $1/p$, giving
$|D_S|\le C_w^4/q_1\ll_J L^{-J}$. For example, for a given $J$ take $b>J+J_0+2010$, since
$uv\le4D^2=L^{2000+o(1)}$. The implied constants can be ineffective.

\subsection{The factors at the primes and the real integral}
Recall $C(d,c)$ from Section~\ref{common} and put
\begin{equation*}
 v_T(\xi)=\int_{2/5}^{4/5}e(\xi z^3)\frac{L\dd z}{\log(Tz)}.
\end{equation*}
For $d,|\xi|\le Q_1$, Siegel--Walfisz~\cite[Corollary~5.29]{IK}
and partial summation give
$f(c/d+\delta)=(T/L)C(d,c)v_T(\xi)+O_J(TL^{-J})$
for every fixed $J$. One may use exponent $J+2J_0+3$ in the prime
counting error to cover the number of classes and the variation
$O(1+|\xi|)$. Integration by parts gives $v_T(\xi)\ll(1+|\xi|)^{-1}$.
Taking $J>3J_0+10$ above and in the nonempty character terms, we get
for the integral of $G_r f^4 e(-n\alpha)$ on \eqref{rot:lift}
\begin{equation}\label{rot:main}
 \frac{VT}{L^4}
 \left(\sum_{d\le Q_1}\sstar_{c\bmod d}
 D_\varnothing(c,d) C(d,c)^4 e(-cn/d)\right)
 \int_{-Q_1}^{Q_1}I_\varnothing(\xi)v_T(\xi)^4 e(-\xi)\dd\xi
 +o(VT/L^4).
\end{equation}
Indeed $|D_S|\ll L^4$ and the total length of the truncated arcs is
$O(Q_1^3 T^{-3})$. Both factors are real by conjugation.

Extending the integral in \eqref{rot:main} to $\mathbb R$ changes it
by $O(Q_1^{-3})$.
Under $s=z^3$, $v_T$ is the positive-sign Fourier transform of
$h_T(s)=L/(3s^{2/3}\log(Ts^{1/3}))$ on $[(2/5)^3,(4/5)^3]$, zero elsewhere.
By Fourier inversion the full integral is
\begin{equation*}
 \int_{\mathbb R^2}\rho(Q(t)/D)\, h_T^{*4}(1-F(Tt)/T^3)\dd t .
\end{equation*}
Here $h_T^{*4}$ is the fourfold convolution. We have
$0<F(Tt)/T^3\le4(0.041)^3<0.001$ on the support. Restricting the first
three convolution variables to $[0.249,0.251]$ puts the fourth in
$[0.246,0.253]$, where the density is bounded below. The required lower
bound follows from the identity
\begin{equation*}
 \int_{\mathbb R^2}\rho(Q(t)/D)\dd t
 =(\pi D/\sqrt{uv})\int_0^\infty\rho(s)\dd s\gg1.
\end{equation*}

Extend the sum in \eqref{rot:main} to all $d$ supported on primes
$\le w$. These include all $d\le Q_1$ and are coprime to $A$.
By Lemma~\ref{units},
only $d\mid 3W$ contribute, and $|C(d,c)|\ll d^{-1/2+\e_0}$.
By \eqref{rot:ds} and the same summation with $d^{1/8}$ as before,
the absolute sum is $O(L^4)$ and its tail $O(L^4 Q_1^{-1/8})=o(1)$.

For $p\le w$ set $l_p=p$ except $l_3=9$ and put
$b_p(z)=(1-1/p)^{-4}\id_{p\nmid B_z}$. The extended sum equals
\begin{equation}\label{rot:euler}
 \prod_{p\le w}\sigma_p,\qquad
 \sigma_p=l_p\rotE\left[b_p(z)
 \id_{F(x,y)+t_1^3+\cdots+t_4^3\equiv n\bmod l_p}\right],
\end{equation}
where $z$ is uniform in two coordinates modulo $l_p$ and the $t_i$
are independent uniform units, independent of $z$. Indeed, expanding
the congruences at each prime gives every reduced fraction with denominator
dividing $3W$ once by the Chinese remainder theorem. Primes absent from
the denominator contribute the zero frequency $\rotE b_p$.

For $p\ge5$, $p\nmid H$, each independent coordinate $x,y$ avoids at
most two residues. Thus $\rotE b_p\ge(1-1/p)^{-4}(1-2/p)^2\ge1-O(p^{-2})$.
The calculation for one prime in \eqref{rot:ds} bounds
$\sum_{c=1}^{p-1}|\rotE_z b_p(z)e(cF/p)|\ll\sqrt p$.
Multiplication by the fourth power of the cubic sum gives
$|\sigma_p-\rotE b_p|\ll p^{-3/2}$. At $p\mid H$ only $j=0\bmod p$
is excluded. Since $F\equiv0\bmod p$, $p\nmid n$ and
$C(p,c)=-1/(p-1)$ for $p\nmid c$, we obtain exactly
\begin{equation*}
 \sigma_p=(1-1/p)^{-3}\left(1-\frac1{(p-1)^4}\right).
\end{equation*}

Only a fixed finite set of primes remains to be checked, all coprime to
$HA$ for large $T$. For the moduli $2,7,9$ take $x=y=0$.
All four forms are units, and the remaining residue is a sum of four
unit cubes by parity at $2$ and \eqref{rot:local} at $7,9$. At other $p\ge5$ take $x,y$ making all
four forms units. By Lemma~\ref{units}, four unit cubes
then suffice to realize the remaining residue. The small factors are therefore bounded below by
positive constants depending only on $p$, and \eqref{rot:euler} is
$\gg1$ uniformly.

\subsection{Distinct primes outside the prescribed set}
\begin{proof}[Proof of Theorem~\ref{thm:rot}]
The lower bounds for both factors in \eqref{rot:main} are uniform
in $A,u,v,r$. Averaging over the roots and summing over the
$Z$ pairs and the $\asymp U/L$ auxiliary primes, we obtain from
\eqref{rot:circle}, after subtracting the minor arc error,
\begin{equation*}
 \mathcal N\gg (U/L)Z\,VT/L^4=\rotX.
\end{equation*}

We return to the positive count \eqref{rot:weighted}. For any
$p\mid H$ the first four primes are congruent to
$ry,-ry,y,-y\bmod p$. They exceed $H$, so $p\nmid y$. Also
$r\not\equiv\pm1\bmod p$ since $p>4D>u+v$. Thus these four primes
are distinct and their range is disjoint from the last four.
For each $0<t\ll T^3$ we have
\begin{equation*}
 \sum_{(u,v)\in\rotU}R_g(t)\ll ZL^4\max_{1\le m\ll T_0}\tau(m)
 \le T^{o(1)}
\end{equation*}
by Lemma~\ref{rot:lattices} and the bounded number of auxiliary prime
divisors of $t$. Each of the $O(T^3)$ ordered quadruples with a
repetition among the last four primes determines at most one $t$,
so the loss is $O(T^{3+o(1)})=o(\rotX)$.

We next remove the representations meeting $\mathcal S$.
Write $\delta=|\mathcal S|/T$, $B(t)=\sum_{(u,v)\in\rotU}R_g(t)$ and
$J(t)=R(n-H^2t)$. Write $B_*(t)$ and $J_*(t)$ for the respective parts
in which at least one of the four prime bases belongs to $\mathcal S$.
We work directly with the nonnegative prime weights in \eqref{rot:weighted}.
The weight lost, even if we include repetitions, is at most
$\sum_t(B_*(t)J(t)+B(t)J_*(t))$.

We control the loss by combining a high moment of $B$ with first
moments of the restricted counts. The estimates we need are
\begin{equation}\label{ninth}
 \sum_t B(t)^9\ll Z^9 X D L^{547},\qquad
 \sum_t B_*(t)\ll ZX\delta L^3,\qquad
 \sum_t J_*(t)\ll\delta T^4/H^2 .
\end{equation}
Indeed, for fixed $u,v,r$ each positive $t$ in the support has at
most three possible divisors $A\in\rotA$, each fixing $m$.
Use convexity first over the directions and then over the pairs.
By \eqref{rot:mom} with $j=9$ we get
\begin{equation*}
 \sum_t B(t)^9\ll Z^9|\rotA| L^{36}\max_{u,v,r}\sum_m a_r(m)^9
 \ll Z^9 (U/L)L^{36} DV L^{512}.
\end{equation*}
This proves the first estimate since $X=UV$. For the second fix $u,v,r,A$,
a position and a forbidden prime. One of $x,y$ is then fixed, and
the other lies in one class modulo $H$ because $r$ is a unit. This gives
$O(Z|\rotA|L^4|\mathcal S|T/H)$ in total. For the last sum fix the
forbidden prime in a specified position and two other primes. The
remaining cube is prescribed modulo $H^2$, and cubing permutes the units.
All four primes exceed $H$, so there are $O(T/H^2)$ choices for the
remaining prime, each determining $t$.

Since $0\le B_*\le B$ and $0\le J_*\le J$, H\"older's inequality,
\eqref{rot:coeff} and \eqref{ninth} give
\begin{align*}
 \frac{\sum_t B_*(t)J(t)}{\rotX}
 &\le\frac{(\sum B_*)^{7/16}(\sum B^9)^{1/16}(\sum J^2)^{1/2}}{\rotX}
 \ll \delta^{7/16}D^{9/16} L^{181/2},\\
 \frac{\sum_t B(t)J_*(t)}{\rotX}
 &\le\frac{(\sum B^9)^{1/9}(\sum J_*)^{7/9}(\sum J^2)^{1/9}}{\rotX}
 \ll \delta^{7/9}D L^{692/9}.
\end{align*}
Here $\rotX=ZXT/L^5$ and $XD=T^3/H^2$. With $D=L^{1000+o(1)}$
and $\delta\le L^{-1500}$ these are respectively
$O(L^{-13/4+o(1)})$ and $O(L^{-808/9+o(1)})$. Hence the distinct
solutions outside $\mathcal S$ have total weight $\gg\rotX$.

Since $(u,v)=1$, the identity
$\gcd(p_1+p_2,p_3+p_4)=2HA$ recovers $A$ from the ordered
tuple. It then determines $u,v,x,y$. Since $(y,H)=1$, the
root $r$ is unique as well. Each tuple has weight at most $L^4/M$.
Consequently, by Lemma~\ref{rot:params},
\begin{equation*}
 \Rc(n;\mathcal S)\gg \frac{M\rotX}{L^4}
 =\frac{MZT^4}{DH^2L^9}\ge T^4\exp\{-C_2(\log L)^4\}
\end{equation*}
for some absolute constant $C_2$. Indeed, $MZ\ge D$ and
$2\log H+9\log L\ll(\log L)^4$. Since $T^3=n$ and
$\log L=\log\log n-\log3$, this proves \eqref{clower}
after enlarging the constant.
\end{proof}
\section*{Acknowledgments}

GPT was used in the exploratory research of Theorems 1.1 and 1.2 and in the preparation of this manuscript.

\setlength{\bibsep}{4pt plus 1pt minus 0.5pt}

\end{document}